\documentclass[a4paper,11pt,fullpage]{amsart}
\usepackage[english]{babel}
\usepackage{tikz}
\usepackage[left=1in,right=1in,top=1in,bottom=1in]{geometry}

\usepackage{amsmath,amssymb,latexsym,soul,cite,amsthm,color,enumitem,graphicx,tikz, mathtools}
\usepackage[expansion=false]{microtype}

\usepackage{float}

\usepackage[colorlinks=true, urlcolor=blue, citecolor=red, linkcolor=blue]{hyperref}
\usepackage{amsmath}
\usepackage{amsthm}
\usepackage{amsfonts}
\usepackage{amssymb}
\usepackage{amsxtra}
\usepackage{latexsym}
\usepackage{ifthen}
\usepackage{cite}
\usepackage{esint}

\usepackage{epic}
\usepackage{eepic}
\usepackage{xcolor} 
\usepackage{stmaryrd}

\DeclareMathOperator*{\osc}{osc}
\newcommand{\K}{{\mathcal K}}

\numberwithin{equation}{section}
\newtheorem{theorem}{Theorem}[section]
\newtheorem{lemma}{Lemma}[section]
\newtheorem{remark}{Remark}[section]

\newtheorem{corollary}{Corollary}[section]
\newtheorem{propo}{Proposition}[section]

\def\XXint#1#2#3{{\setbox0=\hbox{$#1{#2#3}{\int}$}
     \vcenter{\hbox{$#2#3$}}\kern-.5\wd0}}

\begin{document}

\title{The Weak Harnack inequality\\
for sign-changing slow diffusion}

\author[S. Ciani \& M. Galeotti \& I.I. Skrypnik]{S. Ciani \& M. Galeotti \& I.I. Skrypnik}

\begin{abstract} \noindent We prove a parabolic weak Harnack inequality for unbounded sign-changing solutions to doubly nonlinear slow diffusion operators, with measurable and bounded coefficients. As an application, we take advantage of the special form of the weak Harnack inequality in the doubly-degenerate regime to show a new proof of the H\"older continuity of solutions. 
\vskip0.2 cm 

    
    \vskip0.2 cm 
    

\end{abstract}

  \maketitle
  
	\begin{center}
		\begin{minipage}{9cm}
			\small
			\tableofcontents
		\end{minipage}
	\end{center}
\pagestyle{myheadings} \thispagestyle{plain}
\markboth{  }
{Weak Harnack type inequality $\&$ Expansion of Positivity }
\section{Introduction}\label{Introduction}
Let $\Omega$ be an open bounded subset of $\mathbb{R}^N$, and for $T>0$ let $\Omega_T \subset \mathbb{R}^{N+1}$ be the cylinder $\Omega\times [-T, T]$.  We are concerned with parabolic equations with measurable coefficients such as
 \begin{equation}\label{eq1.1}
 \frac{\partial}{\partial t}\big(|u|^{q-1} u\big)- div \mathbf{A}(x, t, u, D u)=0\,.
 \end{equation}
We assume that the vector field $\mathbf{A} :\Omega_T\times \mathbb{R}^{N+1}\rightarrow  \mathbb{R}^N$
is Carath\'eodory;
% \footnote{$\mathbf{A}(\cdot, \cdot, u, \xi)$ is Lebesgue measurable for $(u,\xi)\in \mathbb{R}^{N+1}$, and
%  $\mathbf{A}(x, t, \cdot, \cdot)$ is continuous for almost all $(x,t)\in \Omega_T$.}
\noindent and it satisfies structure conditions that are close to the ones embodied by the $p$-Laplacian operator, i.e.
 \begin{equation}\label{eq1.2}
 \begin{cases}
 \mathbf{A}(x, t, u, \xi)\,\xi\geqslant K_1\,|\xi|^p,\quad \xi\in \mathbb{R}^N,\\
 |\mathbf{A}(x, t, u, \xi)|\leqslant K_2\,|\xi|^{p-1},\quad 0< q< p-1,
 \end{cases}
 \end{equation}
for given positive constants $K_1$, $K_2$. Parabolic operators as \eqref{eq1.1} bear Leibenson's filtration equation (c.f. \cite{Leibenson}) as prototype
\begin{equation} \label{Liebenson}
    \frac{\partial}{\partial t}\big(|u|^{q-1} u\big)- div ( |D u |^{p-2} D u) =0\,,
\end{equation}
and have a strong connection with physical world applications, mainly as model for the flow of fluids in porous media (c.f. \cite{Ben-Origin} and Chapter 2 of \cite{Bog3}). 
We refrain from describing here the origin of the problem, since it would depart too far from our purpose, that is concerned with the description of the qualitative properties of solutions to \eqref{eq1.1} (see \cite{Kal} for the first survey). A rather precise account of the existence theory can be found in \cite{ANV} and its references. Comparing the point-wise regularity theory available for the $p$-Laplacian operator (see for instance \cite{DiB1}, \cite{DiB2} or \cite{DiB3}), the crucial problem of the point-wise regularity for solutions to \eqref{Liebenson} is that the equation is not invariant under translation of the solution; in other words, $(u+c)$ is not a solution to \eqref{Liebenson} anymore. This apparently innocent lack results in an encumbered and fragmented regularity theory: Harnack-type inequality and various classical measure-theoretical arguments {\it à la} DiBenedetto (c.f. \cite{DiB1}) cannot be used as usual to infer continuity of the solutions, see \cite{Cia1} for a discussion. The scope of the present work is to show a form of the weak Harnack inequality, consisting of an estimate of the form
\[\mathcal{I}=\bigg( \fint_{B_r} \beta(\mu^+,\, u(x,0))\, dx \bigg)^{\frac{1}{q}} \leq \gamma \inf_{\mathcal{Q}_{r}(\mathcal{I})}\bigg( \mu^+-  u\, \bigg), \qquad \gamma>1,\]
that takes into consideration the difference between the solution and its supremum $\mu^+$ in a reference cylinder $Q_o$, with $\mathcal{Q}_r(\mathcal{I}) \subset Q_o \subset \Omega_T$ (or infimum, with the appropriate modifications) through a suitable nonlinear function $\beta$. The latter estimate can indeed be used to show, in the doubly degenerate case, that solutions are H\"older continuous.  

\subsection{Main Results} \label{sec: main results}
We present here the weak Harnack inequality for sign changing solutions. Let us assume, without loss of generality and for ease of exposition, that $(0, 0)\in \Omega_T$. Let $T_o \in (0,T)$ and $R_o \in (0,1)$ be numbers such that $Q_o= B_{R_o} \times [0,\, T_o] \subset \Omega_T$, being $B_{R_o}\subset \mathbb{R}^N$ the ball of radius $R_o$. Let us define
\[\mu^+_o= \bigg( \sup_{Q_o} u\, \, \bigg), \quad \text{or} \quad  \mu^-_o= \bigg( \inf_{Q_o} u\,\bigg)\,,\] 
and for $(v,s) \in \mathbb{R}^2$,  the nonnegative function
\begin{equation}\beta(v,s)= \begin{cases} |v|^{q-1}v-|s|^{q-1}s\,, & v\ge s,\\
|s|^{q-1}s-|v|^{q-1}v\,, & v<s\,.
\end{cases} \end{equation}
\begin{theorem}\label{th1.2}
Let $0<q< p-1$ and let $u$ be a local, weak sub (super)-solution to \eqref{eq1.1},\eqref{eq1.2} in $\Omega_T$ which is locally bounded from above (below). Then, there exist numbers $B,C_0>1$, and $\epsilon_*$, $\sigma_0 \in (0, 1)$ depending only on the data (see Section \ref{sec: not-const}), with the following property.\newline \noindent Let us denote with $R=2 C_0 r$ and,
% let $\mu^+_{\mathcal{I}}$ ($\mu^-_{\mathcal{I}}$) be a number such that
% \begin{equation*}
% \mu^+_{\mathcal{I}}\geqslant \bigg(\sup\limits_{Q^*(R,\mathcal{I})} u\,\bigg) \, , \qquad \quad \bigg(\mu^-_{\mathcal{I}}\leqslant \inf\limits_{Q^*(R,\mathcal{I})} u\bigg),
% \end{equation*} where,
with a little abuse of notation, let us define
$$\mathcal{I}:=\bigg(\fint\limits_{B_r}  \, \beta(\mu^{\pm}_o\,, u(x,0))\,dx\bigg)^{\frac{1}{q}}$$
and finally assume that the following geometric inclusion holds
\[Q^*(R,\mathcal{I}):=B_{R}\times(0,\,  B\, \mathcal{I}^{q-p+1} r^{p})\subset Q_o\subset \Omega_T.\]
If the inequality  
\begin{equation}\label{eq1.8}
\pm \mu^{\pm}_o\leqslant \epsilon_*\, \mathcal{I},
\end{equation}
is valid, then
\begin{equation}\label{eq1.9}
\sigma_0\,\mathcal{I}\leqslant \mp\, \,  u(x, t)\, ,\quad x\in B_{2r},
\end{equation}
for all time levels
\begin{equation}\label{eq1.10}
t\in \left(\frac{
B}{2}\,\mathcal{I}^{q-p+1}\,r^p, \, B\,\mathcal{I}^{q-p+1}\,r^p\right).
\end{equation}
\end{theorem} 
\noindent Two remarks are in order.

\begin{enumerate}
    \item Estimate \eqref{eq1.9} may look weird at a first glance in matters of sign. Let us consider $\mu_o^+>0$ to simplify. Then, condition \eqref{eq1.8} prescribes that $u(x,0)$ has negative mean in the ball, more precisely,
    \[0<(\mu_o^+)^q(1-\epsilon_*^q) \leq  \fint_{B_{r}}-|u(x,0)|^{q-1}u(x,0) \, dx,\] and \eqref{eq1.9} shows that {\it the negativity} of $u$ spreads to $B_{2r} \times (B\,\mathcal{I}^{q-p+1}\,r^p/2\,, \,\, B\,\mathcal{I}^{q-p+1}\,r^p)$.
    \vskip0.2cm \noindent 
\item The abuse of notation on the number $\mathcal{I}$ concerns the fact that this number is associated to $\mu^+_o$ in one case and to $\mu^-_o$ in the other; hence it represents two different numbers in two different cases. As explained in \cite{Bau} Remark 1.1, the geometric request on $Q^*(R, \mathcal{I})$ can be dispensed with, at the price of adding to \eqref{eq1.9} the term $(Br^p/T_o)^{\frac{1}{p-q-1}}$ .
\end{enumerate}

\begin{center}
    \begin{tikzpicture}[x=1cm,y=1cm,line join=round,line cap=round,
                    font=\small] transform shape

% Schematic space-time cylinders.  The vertical direction represents time.
% No TikZ libraries beyond the core package are required.

% --- Ambient space-time cylinder Omega_T ---
\def\OuterRx{3.05}
\def\OuterRy{0.72}
\def\OuterH{5.05}
\def\InnerRx{2.25}
\def\InnerRy{0.53}
\def\InnerH{3.65}
\def\StarRx{1.35}
\def\StarRy{0.34}
\def\StarH{2.05}

% Ambient domain (drawn as a large cylinder for schematic purposes).
\path[fill=blue!5]
  (-0.15,0) ellipse ({\OuterRx} and {\OuterRy});
\path[fill=blue!5]
  (-0.15,\OuterH) ellipse ({\OuterRx} and {\OuterRy});
\draw[blue!55!black,thick]
  (-0.15,0) ellipse ({\OuterRx} and {\OuterRy});
\draw[blue!55!black,thick]
  (-0.15,\OuterH) ellipse ({\OuterRx} and {\OuterRy});
\draw[blue!55!black,thick]
  (-0.15-\OuterRx,0) -- (-0.15-\OuterRx,\OuterH);
\draw[blue!55!black,thick]
  (-0.15+\OuterRx,0) -- (-0.15+\OuterRx,\OuterH);
\draw[blue!55!black,densely dashed]
  (-0.15-\OuterRx,0) arc[start angle=180,end angle=360,
                          x radius=\OuterRx,y radius=\OuterRy];

% Reference cylinder Q_o = B_{R_o} x [0,T_o].
\path[fill=green!18,draw=green!45!black,thick]
  (0,0.12) ellipse ({\InnerRx} and {\InnerRy});
\path[fill=green!12]
  (0,\InnerH) ellipse ({\InnerRx} and {\InnerRy});
\draw[green!45!black,thick]
  (0,\InnerH) ellipse ({\InnerRx} and {\InnerRy});
\draw[green!45!black,thick]
  (-\InnerRx,0.12) -- (-\InnerRx,\InnerH);
\draw[green!45!black,thick]
  (\InnerRx,0.12) -- (\InnerRx,\InnerH);
% \draw[green!45!black,densely dashed]
%   (0,0.12) arc[start angle=180,end angle=360,
%                 x radius=\InnerRx,y radius=\InnerRy];

% Intrinsic cylinder Q^* = B_R x (0,T_*), with T_* = B (I_+^*)^{q-p+1} r^p.
\path[fill=orange!35,draw=orange!65!black,thick]
  (0,0.18) ellipse ({\StarRx} and {\StarRy});
\path[fill=orange!25]
  (0,\StarH) ellipse ({\StarRx} and {\StarRy});
\draw[orange!65!black,thick]
  (0,\StarH) ellipse ({\StarRx} and {\StarRy});
\draw[orange!65!black,thick]
  (-\StarRx,0.18) -- (-\StarRx,\StarH);
\draw[orange!65!black,thick]
  (\StarRx,0.18) -- (\StarRx,\StarH);
% \draw[orange!65!black,densely dashed]
%   (0,0.18) arc[start angle=180,end angle=360,
%                 x radius=\StarRx,y radius=\StarRy];

% Time axis and labels.
\draw[->,very thick] (4.25,0.12) -- (4.25,5.55)
  node[above] {$t$};
\node[anchor=south] at (-0.15,5.78) {$\Omega_T$};
\node[anchor=east,align=right] at (-0.10,3.45)
  {$Q_o$};
\node[anchor=east,align=right] at (--0.30,2.00)
  {$Q^*(R,\mathcal{I})$};

% Time levels.
\draw[gray!75,densely dotted] (0,\OuterH) -- (4.08,\OuterH);
\node[anchor=west] at (4.38,\OuterH) {$T$};
\draw[gray!75,densely dotted] (0,\InnerH) -- (4.08,\InnerH);
\node[anchor=west] at (4.38,\InnerH) {$T_o$};
\draw[gray!75,densely dotted] (0,\StarH) -- (4.08,\StarH);
\node[anchor=west] at (4.38,\StarH) {$B(\mathcal I^*)^{q-p+1}r^p$};
\node[anchor=east] at (5.38 ,0.3) {$t=0$};

% Radius annotations, placed below the visible front edge.
\node at (1.6,0) {$R$};
\node at (2.37,-0.15) {$R_o$};

% Nesting conditions.
\node[align=center] at (0,-1.15)
  {};
\node[align=center,font=\footnotesize,text=blue!55!black] at (0,-2)
  {Illustration of the geometric assumption : 
   $Q^*(R, \mathcal{I})=Q_{R, B\, \mathcal{I}^{q-p+1} r^{p}}\subset Q_o\subset\Omega_T$.};

\end{tikzpicture}
\end{center}

\noindent Theorem \ref{th1.2} implies in the doubly-degenerate regime a complete weak Harnack inequality.

 \begin{corollary} \label{cor: wh}
 Under the assumptions of Theorem \ref{th1.2}, let also $p>2$ and assume that for two numbers $\Lambda >\epsilon_*$  we have
 \begin{equation}\label{eq1.11}
 \epsilon_*\,\mathcal{I} \leqslant \pm \mu^{\pm}_o\leqslant \Lambda\,\mathcal{I}\,.
 \end{equation}
Then there exist numbers $\bar{B} \gg B>1$, $\bar{\sigma}_0\in (0, 1)$ depending only on the data and $\Lambda$ such that
 \begin{equation}\label{eq1.12}
 \bar{\sigma}_0\,\mathcal{I}\leqslant \pm\big(\mu^{\pm}_o-u(x, t)\big),\quad x\in B_{2r},
 \end{equation}
 for all time levels
 \begin{equation}\label{eq1.13}
 t\in \bigg( \frac{1}{2}\bar{B} \mathcal{I}^{q-p+1}\,r^p, \bar{B} \mathcal{I}^{q-p+1}\,r^p\bigg),
 \end{equation}
 provided that \[ \bar{B}\mathcal{I}^{q-p+1}\,r^p  < T_o\,.\]
 \end{corollary}

\begin{center}
    
\begin{tikzpicture}[scale=1.05, transform shape]

% Time axis
\draw[->, thick] (-0.4,0) -- (10.8,0)
    node[right] {$t$};

% Marked time levels
\draw[thick] (0,0.12) -- (0,-0.12);
\draw[thick] (3.2,0.12) -- (3.2,-0.12);
\draw[thick] (6.2,0.12) -- (6.2,-0.12);
\draw[thick] (9.5,0.12) -- (9.5,-0.12);

% Highlighted interval where (1.10) holds
\draw[very thick, orange] (3.2,0) -- (6.2,0);

% Labels below the axis
\node[below=5pt] at (0,0) {$0$};

\node[below=7pt, align=center] at (3.2,0)
    {$\frac12 \bar{B} I^{q-p+1}r^p$};

\node[below=7pt, align=center] at (6.2,0)
    {$\bar{B} I^{q-p+1}r^p$};

\node[below=7pt, align=center] at (9.5,0)
    {$T_o$};

% Interval annotation
\draw[<->, orange, thick] (3.2,1.0) -- (6.2,1.0);
\node[above=3pt, orange, align=center] at (4.7,1.0)
    {Conclusion \eqref{eq1.12}};

% Outer cylinder annotation
\draw[<->, blue, thick] (0,-1.5) -- (9.5,-1.5);
\node[below=3pt, blue] at (4.75,-1.5)
    {length of $Q_o$};

\end{tikzpicture}

\end{center}

\begin{remark}
In the case of non-negative super-solutions, Theorem \ref{th1.2} is known since Kuusi's paper for the degenerate parabolic $p$-Laplacian
($q=1$) in \cite{Kuu} (see also \cite{Bau, Li}).
\end{remark}

\subsection{Method, Novelty and Significance}
Parabolic weak Harnack inequalities such as the one in \cite{Tru} (see also \cite{CGS}) for nondegenerate parabolic equations, are way more involved for degenerate operators shaped on the $p$-Laplacian. This fact, technically, is due to the special form of expansion of positivity (see Theorem \ref{th4.1} below) that prescribes a bound of the initial time super-level sets of the super-solution $|[u(x,0)>M]\cap B_1|/|B_1|$ in terms of the infimum $i(u,M)$ of the nonnegative super-solutions $u$ that has to be calculated in a time interval $[C M^{2-p}/2, \, C M^{2-p}]$, which is itself dependent on the level $M$. Hence the integral
\[\mathcal{I}^{\sigma}=\int_{B_1} u(x,0)^{\sigma}\, dx \leq \sigma \int_0^{\infty} |[u(x,0)>M] \cap B_1| M^{\sigma-1} \, dM,\quad \qquad \sigma \in (0,1),\] is bounded from above by a function $i(u,M)$ that is not comparable with $i(u,\mathcal{I})$, as wished. In order to overcome this difficulty, we use the strategy of \cite{Kuu}, nowadays called ``hot and cold alternative" see Section \ref{sec: hot and cold}, through the modern formulation of \cite{DiB3}.\newline \noindent Some first results of weak-Harnack estimates in this direction seem to be the ones of \cite{Leh}, \cite{Li}, while more recently in \cite{Bau} there has been shown a result valid for the full slow regime. In these works, nonnegative super-solutions are considered, and unfortunately the weak Harnack estimate cannot be applied to $\mu^+-u$, for the causes above described. On the other hand, Theorem \ref{th1.1} and Corollary \ref{cor: wh} can be applied also to sign-changing super-solutions and take into account the translation property with $\mu^+$. To the extent of our knowledge, Theorem \ref{th1.2} consists of the first Weak Harnack inequality for sign-changing solutions. We show the value of our method by giving a new proof  of the known result concerning the H\"{o}lder continuity of locally bounded, sign changing solutions (see for example \cite{Cia2}, and \cite{Bog2}, \cite{CasHen}, \cite{Skr}), in the Appendix, Section \ref{sec:app}. Our proof is different from the previous ones and based on a new expansion of positivity, Theorem \ref{th1.1}.

\subsection{Applications} Weak Harnack inequalities are very useful tools, when it comes to prove fine boundary regularity (see for instance \cite{Zie}, \cite{Skr2}, \cite{GiaLia}, \cite{Cia3}) and rigidity results as Phragm\'en Lindel\"of-type (see for instance \cite{Gla}, \cite{Zan}), or Liouville-type. Anyhow, in order to be applied in these contexts, it is usually crucial to apply the weak Harnack estimate to translations $(\mu^+-u)$, which are forbidden by the special form of equation \eqref{Liebenson}; Corollary \ref{cor: wh} is instrumental for such applications. 

\newpage

\section{Notation} In this section we collect the notation that we will use in the development of the paper. 
 \subsection{Constant tracing} \label{sec: not-const} The numbers $K_1$, $K_2$, $p$, $q$, $N$ involved in \eqref{eq1.1}-\eqref{eq1.2} are further
 referred to as {\it the data} and  we will write $\gamma$ as a generic positive constant that can be quantitatively determined a priori only in terms of {\it the data} and that can change from line to line. 
 \subsection{Geometry} For fixed $r, \eta >0$ we define the following  cylinders 
$$Q^{-}_{r, \eta}(y, s):=B_r(y)\times (s-\eta, s),\quad Q^{+}_{r, \eta}(y, s):=B_r(y)\times (s, s+\eta),$$
and
$$Q_{r, \eta}(y, s):=Q^-_{r, \eta}(y, s)\cup Q^+_{r, \eta}(y, s).$$
\subsection{Analysis} Integral averages of a given function $f: \mathbb{R}^{N+1} \rightarrow \mathbb{R}$, are marked as usual
\[\fint\limits_E f(x,t)\,dx:=\frac{1}{|E|}\int\limits_{E\times \{t\}} f\,dx, \qquad \text{for} \quad E \subset \subset \mathbb{R}^N.\]
For any $a \in \mathbb{R}$  we also use the notation $a_{\pm}:= \max(\pm a, 0)$. We denote by $\sup_Q f$ or $\inf_{Q} f$ the {\it essential} supremum and infimum of $f$ over $Q \subset \subset \mathbb{R}^{N+1}$. Finally, (only) in what follows, we denote by $Df$ the weak spatial gradient of $f(x,t)$ and by $f_t$ its weak time-derivative.

\section{Preliminaries}

\subsection{Notion of Solution} \label{sec:def-sol}

A function
\begin{equation*}
u\in C_{loc}(0, T; L^{q+1}_{loc}(\Omega))\cap L^p_{loc}(0, T; W^{1, p}_{loc}(\Omega))
\end{equation*}
 is a local, weak sub(super)-solution to \eqref{eq1.1}, \eqref{eq1.2}, if for every
 compact set $E\subset \Omega$ and every sub-interval $[t_1,  t_2] \subset (0, T]$ the following inequality is valid
\begin{equation}\label{eq2.1}
\int\limits_{E}|u|^{q-1} u\,\zeta\,dx\Big|^{t_2}_{t_1}+\int\limits_{t_1}^{t_2}\int\limits_E\big\{-|u|^{q-1} u \zeta_t+ \mathbf{A}(x, \tau, u, D u)\cdot D\zeta\big\}\,dx\,d\tau \leqslant (\geqslant ) 0,
\end{equation}
 for all non-negative test functions
 $$\zeta \in W^{1, q+1}_{loc}(0, T; L^{q+1}(E))\cap L^p_{loc}(0, T; W^{1, p}_0(E)).$$
A function $u$  that is both a local weak sub-solution and a local weak super-solution to \eqref{eq1.1}, \eqref{eq1.2} is  a local weak solution.

\subsection{Propagation of Positivity in Measure}
The following lemma forwards the positivity in measure of sub(super)-solutions  in the time direction. In order to keep generality, let us construct a cylinder $Q^-_{r, \theta}(y, s) \subset\Omega_T$,
%Q^-_{r, \theta}(y, s) \subset Q^-_{8r, 8\theta}(y, s)\subset \Omega_T$.
For a function $u: \Omega_T \rightarrow \mathbb{R}$, locally bounded from above (below), let $\mu^+$ ( $\mu^-$) be a number such that
\[\mu^+\geqslant \bigg(\sup\limits_{Q^-_{r, \theta}(y, s)} u\, \bigg) \quad \text{or, respectively}\quad \Big(\mu^-\leqslant \inf\limits_{Q^-_{r, \theta}(y, s)} u\Big).\]

\begin{lemma}\label{lem2.4}
Let $u$ be a locally bounded from above (below), local, weak sub (super)-solution to \eqref{eq1.1},\eqref{eq1.2} in $\Omega_T$.
Let with some $\mathcal{K}> 0 $, $\alpha\in (0, 1)$ and some $\tau \in (s-\theta, s)$ there holds
\begin{equation}\label{eq2.4}
\big|B_r(y)\cap\big\{\mp u(\cdot, \tau)< \mathcal{K}\big\}|\leqslant (1-\alpha)\,|B_r(y)|.
\end{equation}
There exist constants $\delta$, $\epsilon$, $\bar{\epsilon} \in (0, 1)$ depending only on the data and $\alpha$ such that if
\begin{equation}\label{eq2.5}
\pm \mu^{\pm}\leqslant \bar{\epsilon}\,\mathcal{K}
\end{equation}
then
\begin{equation}\label{eq2.6}
\big|B_r(y)\cap \big\{\mp u(\cdot, t)\leqslant \epsilon  \mathcal{K}\big\}\big| \leqslant \big(1-\frac{1}{8}\alpha\big)\,|B_r(y)|,
\end{equation}
for all 
$$\tau \leqslant t \leqslant \tau+\delta\,\eta,\quad \eta=\mathcal{K}^{q-p+1}\,r^{p},$$
provided that
\begin{equation*}
Q^+_{r, \delta\eta}(y, \tau)\subset Q^-_{r, \theta}(y, s)\subset \Omega_T.
\end{equation*}
\end{lemma}

\begin{proof}
For $\sigma \in (0, 1)$ to be chosen later define the cutoff function $\zeta(x)\in C^1_0(B_r(y))$, 
\[\zeta(x)=1\text{ in }B_{r(1-\sigma)}(y),\quad
0\leqslant \zeta(x)\leqslant 1,\quad |D\zeta(x)|\leqslant \frac{1}{\sigma\,r}
\]
and use inequalities \eqref{eq2.2} for the function $(u\pm \mathcal{K})_{\pm}$, using  \eqref{eq2.5} we obtain for all $t\in (\tau, \tau+\delta\,\eta)$
\begin{equation}\label{eq2.7}
	\begin{split}
\int\limits_{B_{r(1-\sigma)}(y)\times\{t\}}\tilde{g}_{\pm}(u,  \mathcal{K})\,dx
&\leqslant \int\limits_{B_{r}(y)\times\{\tau\}}\tilde{g}_{\pm}(u,  \mathcal{K})\,dx
	+\gamma\int\limits^{\tau+\delta\eta}_{\tau}\int\limits_{B_r(y)}(u\pm  \mathcal{K})^{p}_{\pm}|D\zeta|^{p}\,dx dt\\
&\leqslant \int\limits_{B_{r}(y)\times\{\tau\}}\tilde{g}_{\pm}(u,  \mathcal{K})\,dx
	+\frac{\gamma \delta \eta}{\sigma^{p}r^{p}}((1+\bar{\epsilon}) \mathcal{K})^{p}|B_r(y)|\\
&\leqslant \int\limits_{B_{r}(y)\times\{\tau\}}\tilde{g}_{\pm}(u,  \mathcal{K})\,dx+
\frac{\gamma\,\delta}{\sigma^{p}}\mathcal{K}^{q+1}|B_r(y)|,
\end{split}
\end{equation}
where $\tilde{g}_{\pm}(u, \mathcal{K})=q\int\limits^{(u\pm \mathcal{K})_{\pm}}_0 |z- \mathcal{K}|^{q-1}\,z\,dz$.
Moreover, by \eqref{eq2.5},	
\begin{equation}\label{eqB}
	\begin{split}
\widetilde g_\pm(u,\K)&\leq q\int_0^{\K\pm\mu^\pm}|z-\K|^{q-1}z\, dz\\
&=q\int_0^\K y^{q-1}(\K-y)\, dy+q\int_0^{\pm\mu^\pm}z^{q-1}(z+\K)\, dz\\
&\leqslant\frac{ \mathcal{K}^{q+1}}{q+1}\big(1+(q+1)\bar{\epsilon}^q+q \bar{\epsilon}^{q+1}\big)\leqslant \frac{ \mathcal{K}^{q+1}}{q+1}\big(1+2(q+1)\bar{\epsilon}^q\big).
\end{split}
\end{equation}
we can also find a lower bound on $B_{r(1-\sigma)}\cap\{\mp u\leq \epsilon\K\}$,
\begin{equation}\label{eqZ}
\tilde{g}_{\pm}(-\epsilon  \mathcal{K},  \mathcal{K})=q\int\limits^{-\epsilon  \mathcal{K}}_{- \mathcal{K}}|z|^{q-1}(z+ \mathcal{K})\,dz=
q \mathcal{K}^{q+1}\int\limits^1_\epsilon z^{q-1}(1-z)\,dz\geqslant \frac{\mathcal{K}^{q+1}}{q+1}\big(1-(q+1)\epsilon^q\big).
\end{equation}
Putting the results from \eqref{eq2.7} and \eqref{eqB} inside \eqref{eqZ},
we obtain for all $t\in (\tau, \tau+\delta\,\eta)$,
\begin{equation*}
\frac{\mathcal{K}^{q+1}}{q+1}\big(1-(q+1)\epsilon^q\big)|B_{r(1-\sigma)}(y)\cap\big\{\mp u(\cdot, t)\leqslant \epsilon \mathcal{K}\big\}|
\leqslant
%\leqslant \tilde{g}_{\pm}(-\epsilon \mathcal{K},  \mathcal{K})|B_{r(1-\sigma)}(y)\cap\big\{\mp u(\cdot, t)\leqslant \epsilon  \mathcal{K}\big\}|\leqslant \int\limits_{B_{r(1-\sigma)}(y)\times\{t\}}\tilde{g}_{\pm}(u,  \mathcal{K})\,dx\leqslant\\
%\leqslant
\bigg[\frac{\mathcal{K}^{q+1}}{q+1}\big(1+2(q+1)\bar{\epsilon}^q\big)(1-\alpha)+\frac{\gamma\,\delta}{\sigma^{p}} \mathcal{K}^{q+1}\bigg]|B_r(y)|,
\end{equation*}
which yields
\begin{multline}\label{eq2.8}
|B_{r}(y)\cap\big\{\mp u(\cdot, t)\leqslant \epsilon \mathcal{K}\big\}|\leqslant
\Big[N\sigma+\frac{1+2(q+1)\bar{\epsilon}^q}{1-(q+1)\epsilon^q}(1-\alpha)+\frac{\gamma\,\delta}{\sigma^{p}(1-(q+1)\epsilon^q)}\Big] |B_r(y)|.
\end{multline}
Choose $\bar{\epsilon}$, $\epsilon$ from the conditions
$$1+2(q+1)\,\bar{\epsilon}^q=\frac{1-\alpha/2}{1-\alpha},\quad \text{i.e.}\quad \bar{\epsilon}^q=\frac{\alpha}{4(1-\alpha)(q+1)},$$
$$\frac{1-\alpha/2}{1-(q+1)\epsilon^q}=1-\frac{1}{4}\alpha,\quad \text{i.e.}\quad \epsilon^q=\frac{\alpha}{(4-\alpha)(q+1)},$$
and then, choosing $\sigma$, $\delta$ such that
$$N\,\sigma=\frac{1}{16}\alpha,\quad \delta=\frac{1}{32 \gamma(16N)^p}\,\alpha^{p+1},$$
from \eqref{eq2.8} we arrive at the required \eqref{eq2.6}, which completes the proof of the lemma.
\end{proof}

\subsection{Propagation of Positivity in Measure Involving the Initial Data}

The following lemma forwards the positivity in measure  involving the initial data

\begin{lemma}\label{lem2.5}
Let $u$ be a locally bounded from above (below), local, weak sub (super)-solution to \eqref{eq1.1},\eqref{eq1.2} in $\Omega_T$.
Let with some $\mathcal{K}> 0 $ and some $\tau \in (s-\theta, s)$ hold
\begin{equation}\label{eq2.9}
\mp u(x, \tau)\geqslant \mathcal{K},\quad x\in B_r(y).
\end{equation}
For any $\nu \in (0, 1)$ and $\bar{B}>1$ there exist constants  $\epsilon$, $\bar{\epsilon} \in (0, 1)$ depending only on the data and $\nu$, $\bar{B}$ such that if
\begin{equation}\label{eq2.10}
\pm \mu^{\pm}\leqslant \bar{\epsilon}\,\mathcal{K}
\end{equation}
then
\begin{equation}\label{eq2.11}
\big|B_{\frac{3}{4} r}(y)\cap \big\{\mp u(\cdot, t)\leqslant \frac{1}{2} \epsilon  \mathcal{K}\big\}\big| \leqslant \nu\,|B_{\frac{3}{4} r}(y)|,
\end{equation}
for all 
$$\tau \leqslant t \leqslant \tau+\bar{B}\,\eta,\quad \eta=\mathcal{K}^{q-p+1}\,r^{p},$$
provided that
\begin{equation*}
Q^+_{r, \bar{B}\eta}(y, \tau)\subset Q^-_{r, \theta}(y, s)\subset \Omega_T.
\end{equation*}
\end{lemma}
\begin{proof}
Use inequality \eqref{eq2.2} for the function $(u\pm \epsilon \mathcal{K})_{\pm}$ with a cutoff function $\zeta(x)=1$ on $B_{\frac{3}{4} r}(y)$, $\zeta(x)$ vanishes on $\partial B_r(y)$ and such that $|D \zeta|\leqslant \frac{\gamma}{r}$. The first term on the right-hand side of \eqref{eq2.2} vanishes by \eqref{eq2.9}, while the second term vanishes by our choice of $\zeta$, so, using \eqref{eq2.10} we obtain
$$\sup\limits_{\tau\leqslant t \leqslant \tau+\bar{B}\eta}\int\limits_{B_{\frac{3}{4} r}(y)\times\{t\}} \tilde{g}_{\pm}(u, \epsilon \mathcal{K})\,dx
\leqslant \frac{\gamma}{r^p}\int\limits_\tau^{\tau+\bar{B}\eta}\int\limits_{B_r(y)}(u\pm\epsilon \mathcal{K})^p_{\pm}\,dx dt\leqslant
\gamma \bar{B}(\bar{\epsilon}+\epsilon)^p\mathcal{K}^{q+1}|B_{\frac{3}{4} r}(y)|,$$
where $\tilde{g}_{\pm}(u, \epsilon \mathcal{K})=q\int\limits^{(u\pm \epsilon \mathcal{K})_{\pm}}_0 |z- \epsilon \mathcal{K}|^{q-1}\,z\,dz$.
By the fact 
$$\tilde{g}_{\pm}(-\frac{1}{2}\epsilon  \mathcal{K},  \epsilon \mathcal{K})=q\int\limits^{-\frac{1}{2}\epsilon  \mathcal{K}}_{- \epsilon \mathcal{K}}|z|^{q-1}(z+ \epsilon\mathcal{K})\,dz=
q (\epsilon \mathcal{K})^{q+1}\int\limits^1_{\frac{1}{2}} z^{q-1}(1-z)\,dz\geqslant \gamma (\epsilon \mathcal{K})^{q+1},$$
we obtain
$$\sup\limits_{\tau\leqslant t \leqslant \tau+\bar{B}\eta}\big|B_{\frac{3}{4} r}(y)\cap \big\{\mp u(\cdot, t)\leqslant \frac{1}{2}\epsilon  \mathcal{K}\big\}\big|\leqslant \gamma \bar{B}\,\frac{(\bar{\epsilon}+\epsilon)^p}{\epsilon^{q+1}}|B_{\frac{3}{4} r}(y)|,$$
choosing $\epsilon$, $\bar{\epsilon}$ from the conditions
$$\gamma\, 2^p\,\bar{B}\,\epsilon^{p-1-q}=\nu,\quad \bar{\epsilon}\leqslant \epsilon,$$
we arrive at the required \eqref{eq2.11}, which proves the lemma.
\end{proof}

The following lemma forwards the positivity in measure  as for the parabolic $p$-Laplacian.

\begin{lemma}\label{lem2.6}
Let $q>0$ and $p>2$ and let $u$ be a locally bounded from above (below), local, weak sub (super)-solution to \eqref{eq1.1},\eqref{eq1.2} in $\Omega_T$.
Let with some $\mathcal{K}> 0 $ and some $\tau \in (s-\theta, s)$ hold
\begin{equation}\label{eq2.12}
\pm (\mu^{\pm}-u(x, \tau))\geqslant \mathcal{K},\quad x\in B_r(y),
\end{equation}
and assume that with some $0< \lambda < \Lambda$ there holds
\begin{equation}\label{eq2.13}
\lambda \mathcal{K} \leqslant \pm \mu^{\pm}\leqslant \Lambda \mathcal{K}.
\end{equation}
For any $\nu \in (0, 1)$ and $\bar{B}'>1$ there exists  $\epsilon \in \big(0, \min (1, \frac{1}{2}\lambda)\big)$ depending only on the data and $\nu$, $\bar{B}'$, $\lambda$, $\Lambda$ such that 
\begin{equation}\label{eq2.14}
\big|B_{\frac{3}{4} r}(y)\cap \big\{\pm(\mu^{\pm}- u(\cdot, t))\leqslant \frac{1}{2} \epsilon  \mathcal{K}\big\}\big| \leqslant \nu\,|B_{\frac{3}{4} r}(y)|,
\end{equation}
for all 
$$\tau \leqslant t \leqslant \tau+\bar{B}'\,\eta,\quad \eta=\mathcal{K}^{q-p+1}\,r^{p},$$
provided that
\begin{equation*}
Q^+_{r, \bar{B}'\eta}(y, \tau)\subset Q^-_{r, \theta}(y, s)\subset \Omega_T.
\end{equation*}
\end{lemma}
\begin{proof}
We will provide the proof for sub-solutions, for the super-solutions the proof is almost the same. Choose the cutoff function $\zeta(x)$
as in the previous lemma and use inequality \eqref{eq2.2} with $k=\mu^+-\epsilon \mathcal{K}$
\begin{equation*}
\sup\limits_{\tau\leqslant t \leqslant \tau+\bar{B}'\eta}\int\limits_{B_{\frac{3}{4} r}(y)\times\{t\}} g_{+}(u, \mu^+-\epsilon \mathcal{K})\,dx
\leqslant \frac{\gamma}{r^p}\int\limits_\tau^{\tau+\bar{B}'\eta}\int\limits_{B_r(y)}(u-\mu^++\epsilon \mathcal{K})^p\,dx dt\leqslant
\gamma \bar{B}'\,\epsilon^p\mathcal{K}^{q+1}|B_{\frac{3}{4} r}(y)|.
\end{equation*}
For $0\leqslant z \leqslant u-\mu^++\epsilon \mathcal{K}$
$$\frac{1}{2}\lambda \mathcal{K}\leqslant \mu^+-\epsilon \mathcal{K}\leqslant z+\mu^+-\epsilon \mathcal{K}\leqslant u\leqslant \mu^+\leqslant \Lambda \mathcal{K},$$
and hence
$$g_+(u, \mu^+-\epsilon \mathcal{K})=q \int\limits^{u-\mu^++\epsilon \mathcal{K}}_0|z+\mu^+-\epsilon \mathcal{K}|^{q-1}z\,dz\geqslant \gamma(\lambda, \Lambda)\mathcal{K}^{q-1} (u-\mu^++\epsilon \mathcal{K})^2.$$
Finally, combining the last two inequalities, we obtain
$$\sup\limits_{\tau\leqslant t\leqslant \tau+\bar{B}'\mathcal{K}^{q-p+1} r^p}\big|B_{\frac{3}{4} r}(y)\cap \big\{\pm(\mu^{\pm}- u(\cdot, t))\leqslant \frac{1}{2}\epsilon  \mathcal{K}\big\}\big| \leqslant \gamma(\lambda, \Lambda)
\bar{B}'\,\epsilon^{p-2}|B_{\frac{3}{4} r}(y)|,$$
choosing $\epsilon$ from the condition
$$\gamma(\lambda, \Lambda)
\bar{B}'\,\epsilon^{p-2}=\nu,$$
we arrive at the required \eqref{eq2.14}, which proves the lemma.
\end{proof}

\subsection{A De Giorgi Type Lemma Involving the Initial Data}

\begin{lemma}\label{lem2.9}
Let $u$ be a locally bounded from above (below), local, weak sub (super)-solution to \eqref{eq1.1},\eqref{eq1.2} in $\Omega_T$.
Let with some $\mathcal{K}> 0 $ and some $\tau \in (s-\theta, s)$ hold
\begin{equation}\label{eq2.21}
\mp u(x, \tau)\geqslant \mathcal{K},\quad x\in B_r(y).
\end{equation}
Then, for any $\bar{B}>1$ there exist constants  $\epsilon$, $\bar{\epsilon} \in (0, 1)$ depending only on the data and  $\bar{B}$ such that if
\begin{equation}\label{eq2.22}
\pm \mu^{\pm}\leqslant \bar{\epsilon}\,\mathcal{K}
\end{equation}
then
\begin{equation}\label{eq2.23}
\mp u(x, t)\geqslant \frac{1}{4} \epsilon \mathcal{K},\quad x\in B_{\frac{1}{2} r}(y),
\end{equation}
for all 
$$\tau \leqslant t \leqslant \tau+\bar{B}\,\eta,\quad \eta=\mathcal{K}^{q-p+1}\,r^{p},$$
provided that
\begin{equation*}
Q^+_{r, \bar{B}\eta}(y, \tau)\subset Q^-_{r, \theta}(y, s)\subset \Omega_T.
\end{equation*}
\end{lemma}
\begin{proof}
For fixed $\sigma$, $\epsilon \in (0, 1)$  set 
\[
k:=\frac{1}{4}\epsilon \mathcal{K}(1+\sigma),\quad k':=\frac{1}{4}\epsilon \mathcal{K}(1+\frac{1}{2}\sigma),\quad \rho:=\frac{1}{2}r(1+\frac{1}{2}\sigma),\quad
\rho':=\frac{1}{2}r(1+\frac{1}{4}\sigma),
\]
and also
\[
B:=B_{\rho}(y),\quad  B':=B_{\rho'}(y),\quad I:=(\tau, \tau+\bar{B}\eta),\quad Q:=B\times I,\quad Q':=B'\times I,
\]
and let $\zeta(x)$ be a piecewise
smooth cutoff function vanishing on $\partial B$, $\zeta(x)=1$ on $B'$ and such that $|D\zeta(x)|\leqslant \frac{1}{\rho-\rho'}=\frac{8}{\sigma r}$. Use \eqref{eq2.2} for the function $(u\pm k)_{\pm}$ with $\zeta=\zeta(x)$, the first two terms on the right-hand side of \eqref{eq2.2}
vanish by \eqref{eq2.21} and our choice of $\zeta$, we obtain using \eqref{eq2.22}
\begin{align*}
\sup\limits_{\tau\leqslant t\leqslant \tau+\bar{B}\eta}\int\limits_{B\times\{t\}}\tilde{g}_{\pm}(u, k)\zeta^p\,dx+\iint\limits_{Q}|D(u\pm k)_{\pm}|^p\zeta^p\,dx dt
&\leqslant \frac{\gamma}{(\sigma r)^p}\iint\limits_{Q}(u\pm k)^p_{\pm}\,dx dt \\
&\leqslant\frac{\gamma}{(\sigma r)^p}(\bar{\epsilon}+\epsilon)^p\mathcal{K}^p |Q\cap\{\pm u\geqslant -k\}|\\
&\leqslant \frac{\gamma}{(\sigma r)^p}(\epsilon\mathcal{K})^p |Q\cap\{\pm u\geqslant -k\}|,
\end{align*}
provided $\bar{\epsilon}\leqslant \epsilon.$
Using the algebraic lemma, Lemma \ref{lem2.1} and the facts that
\begin{equation*}
    \begin{cases}\frac{1}{4}\epsilon \mathcal{K} \leqslant k\leqslant \pm u\leqslant |u|+\frac{1}{2}|\pm u-k|\leqslant \pm \frac{3}{2} u\leqslant \pm  \frac{3}{2} \mu^{\pm}\leqslant \frac{3}{2}\bar{\epsilon}\mathcal{K}\leqslant \frac{3}{2}\epsilon \mathcal{K}, &\quad\text{if}\quad \pm u\geqslant k,\\ \quad \\
    \frac{1}{8} \epsilon \mathcal{K} \leqslant \frac{1}{2} k\leqslant |u|+\frac{1}{2}(k\mp u)\leqslant |u|+\frac{1}{2}|\pm u-k|\leqslant 2 k\leqslant \epsilon \mathcal{K},&\quad \text{if} \quad -k\leqslant \pm u\leqslant k,
    \end{cases}
\end{equation*}
we obtain  for $\pm u \geqslant -k$
\begin{align*}
\tilde{g}_{\pm}(u, k)=q\int\limits^{\pm u}_{-k}|z|^{q-1}(z+k) dz
&\geqslant q\int\limits^{\pm u}_{\frac{1}{2}(\pm u-k)}|z|^{q-1}(z+k)\,dz
\geqslant \frac{q}{2}(\pm u +k)\,\int\limits^{\pm u}_{\frac{1}{2}(\pm u-k)}|z|^{q-1}\,dz\\
&=
\frac{1}{2}(\pm u +k)\Big[\pm|u|^{q-1} u- \Big(\frac{1}{2}\Big)^q |\pm u-k|^{q-1}(\pm u-k)\Big]\\
&\geqslant \frac{1}{4 \gamma}(\pm u +k)^2
\Big[|u|+\frac{1}{2} |\pm u-k|\Big]^{q-1}\\
&\geqslant \frac{1}{\gamma}(\epsilon \mathcal{K})^{q-1}(\pm u +k)^2=\frac{1}{\gamma}(\epsilon \mathcal{K})^{q-1}
(u\pm k)^2_{\pm}.
\end{align*}
Finally, we obtain
\begin{multline*}
(\epsilon \mathcal{K})^{q-1}\sup\limits_{\tau\leqslant t\leqslant \tau+\bar{B}\eta}\int\limits_{B\times\{t\}}(u\pm k)^2_{\pm}\zeta^p\,dx+\iint\limits_{Q}|D(u\pm k)_{\pm}|^p\zeta^p\,dx dt\leqslant
\frac{\gamma}{(\sigma r)^p}(\epsilon\mathcal{K})^p |Q\cap\{\pm u\geqslant -k\}|.
\end{multline*}
Using this inequality and Sobolev embedding theorem we get
\begin{align*}
\big(\frac{1}{8}\sigma \epsilon \mathcal{K}\big)^p|Q'\cap\{\pm u\geqslant -k'\}|
&=(k-k')^p|Q'\cap\{\pm u\geqslant -k'\}|\\
&\leqslant \iint\limits_{Q'}(u\pm k)_{\pm}^p\,dx dt \\
&\leqslant \gamma \bigg(\sup\limits_{\tau\leqslant t\leqslant \tau+\bar{B}\eta}\int\limits_{B\times\{t\}}(u\pm k)^2_{\pm}\zeta^p\,dx\bigg)^{\frac{p}{N+2}}\bigg(\iint\limits_{Q}|D\big[(u\pm k)_{\pm}\zeta\big]|^p\bigg)^{\frac{N}{N+2}}\times\\
&\qquad\qquad \times|Q\cap\{\pm u\geqslant -k\}|^{\frac{2}{N+2}}\\
&\leqslant
\gamma (\epsilon \mathcal{K})^{\frac{(1-q)p}{N+2}}\Big(\frac{\epsilon \mathcal{K}}{\sigma r}\Big)^{p\frac{N+p}{N+2}}|Q\cap\{\pm u\geqslant -k\}|^{1+\frac{p}{N+2}},
\end{align*}
which yields
\begin{equation*}
\frac{|Q'\cap\{\pm u\geqslant -k'\}|}{|Q'|}\leqslant \frac{\gamma}{\sigma^\gamma}\bigg(\frac{|Q\cap\{\pm u\geqslant -k\}|}{|Q|}\bigg)^{1+\frac{p}{N+2}}.
\end{equation*}
By iteration, the required \eqref{eq2.23} follows, provided that
$$|Q^+_{\frac{3}{4} r, \bar{B}\eta}(y, \tau)\cap\{\pm u\geqslant -\frac{1}{2}\epsilon \mathcal{K}\}|\leqslant \frac{1}{\gamma}|Q^+_{\frac{3}{4} r, \bar{B}\eta}(y, \tau)|,$$
which holds by Lemma \ref{lem2.5}, provided that
$$\epsilon=\Big(\frac{1}{\gamma \bar{B}}\Big)^{\frac{1}{p-1-q}},\quad \text{and}\quad \bar{\epsilon}\leqslant \epsilon,$$
this completes the proof of the lemma.
\end{proof}
\noindent Next lemma can be proven in a similar way to that of Lemma \ref{lem2.9} and uses Lemmas~\ref{lem2.2}, \ref{lem2.6} and Sobolev embedding theorem.

\begin{lemma}\label{lem2.10}
Let $q>0$ and $p>2$ and let $u$ be a locally bounded from above (below), local, weak sub (super)-solution to \eqref{eq1.1},\eqref{eq1.2} in $\Omega_T$.
Let with some $\mathcal{K}> 0 $ and some $\tau \in (s-\theta, s)$ there holds
\begin{equation}\label{eq2.24}
\pm (\mu^{\pm}-u(x, \tau))\geqslant \mathcal{K},\quad x\in B_r(y),
\end{equation}
assume also that with some $0< \lambda < \Lambda$ there holds
\begin{equation}\label{eq2.25}
\lambda \mathcal{K} \leqslant \pm \mu^{\pm}\leqslant \Lambda \mathcal{K}.
\end{equation}
For any  $\bar{B}'>1$ there exists  $\epsilon \in \big(0, \min (1, \frac{1}{2}\lambda)\big)$ depending only on the data and  $\bar{B}'$, $\lambda$, $\Lambda$ such that 
\begin{equation}\label{eq2.26}
\pm (\mu^{\pm}-u(x, t))\geqslant \frac{1}{4}\epsilon \mathcal{K},\quad x\in B_{\frac r2}(y),
\end{equation}
for all 
$$\tau \leqslant t \leqslant \tau+\bar{B}'\,\eta,\quad \eta=\mathcal{K}^{q-p+1}\,r^{p},$$
provided that
\begin{equation*}
Q^+_{r, \bar{B}'\eta}(y, \tau)\subset Q^-_{r, \theta}(y, s)\subset \Omega_T.
\end{equation*}
\end{lemma}

\section{Expansion of Positivity}
\noindent In this section we prove the following Theorem, which is the most important ingredient for Theorem \ref{th1.2} and can be stated as a result for itself.

\begin{theorem}\label{th1.1}
Let $0< q< p-1$, let $u$ be a locally bounded from above (below), local, weak sub (super)-solution to \eqref{eq1.1},\eqref{eq1.2} in $\Omega_T$. 
Given $\alpha\in (0,1)$, there exist numbers  $B>1$, $\epsilon_*$, $\sigma_0 \in (0, 1)$ depending only on the known data and  $\alpha$ with the following property.\vskip0.1cm \noindent Let $\mathcal{K}>0$ be given, let us assume that 
\[Q^+_{8 r, B\, \mathcal{K}^{q-p+1} r^{p}}(y, \tau):=B_{8r}(y)\times(\tau, \tau +B\, \mathcal{K}^{q-p+1} r^{p})\subset \Omega_T,\]
and let us denote with $\mu^+_{\mathcal{K}}$ (resp. $\mu^-_\mathcal{K}$) a number such that
\begin{equation*}
\mu^+_\mathcal{K}\geqslant \bigg( \sup\limits_{Q^+_{8 r, B\,\mathcal{K}^{q-p+1} r^{p}}(y, \tau)} u\, \, \bigg) \quad \text{or, respectively} \quad  \bigg(\mu^-_\mathcal{K}\leqslant \inf\limits_{Q^+_{8 r, B\, \mathcal{K}^{q-p+1} r^{p}}(y, \tau)} u\bigg).
\end{equation*} If  the following initial measure-information is at stake
\begin{equation}\label{eq1.3}
\big|B_r(y)\cap\big\{\pm(\mu^{\pm}_\mathcal{K}-u(\cdot, \tau))\geqslant \mathcal{K}\big\}\big|\geqslant \alpha\,|B_r(y)|,
\end{equation} 
and the quantitative inequality 
\begin{equation}\label{eq1.4}
\pm \mu^{\pm}_\mathcal{K}\leqslant \epsilon_*\,\mathcal{K},
\end{equation}
holds true, then the bound
\begin{equation}\label{eq1.5}
\mp\,u(x, t)\geqslant \sigma_0\,\mathcal{K},\qquad x\in B_{2r}(y),
\end{equation}
is valid for all time levels 
\begin{equation}\label{eq1.6}
t\in (\tau +\frac{1}{2} B\,\mathcal{K}^{q-p+1}\,r^{p}, \tau +B\,\mathcal{K}^{q-p+1}\,r^{p}).
\end{equation}
\end{theorem}

\begin{remark}
In the case of non-negative super-solutions Theorem \ref{th1.1} yields the known results on the expansion of positivity, see, for example \cite{Bog3}. We observe that in the singular case, i. e. $q>p-1$ a similar result was proved in \cite[Theorem $1.4$]{Skr}.
\end{remark}

\begin{remark}
In the case if condition \eqref{eq1.4} is replaced by
\begin{equation*}
\epsilon_*\,\mathcal{K}\leqslant \pm \mu^{\pm}_\mathcal{K}\leqslant \Lambda\,\mathcal{K},
\end{equation*}
with some $\Lambda >\epsilon_*$, Theorem \ref{th1.1} is known, see \cite[Lemma 3.3]{Bog2}. If  one adds the assumption $\mu^+_\mathcal{K}\geqslant 0$ ($\mu^-_\mathcal{K}\leqslant 0$) then inequality \eqref{eq1.5} yields
\begin{equation}\label{1.7}
\pm \big(\mu^{\pm}_\mathcal{K}-u(x, t))\geqslant \sigma_0\,\mathcal{K},\quad x\in B_{2r}(y),
\end{equation}
for all time levels as in \eqref{eq1.6}.
\end{remark}
 \subsection{Proof of Theorem \ref{th1.1}}
By assumption, in what follows the following conditions hold 
 \begin{equation}\label{eq3.1}
 |B_r(y)\cap\{\pm \big(\mu^{\pm}_\mathcal{K}- u(\cdot, \tau)\big) \geqslant \mathcal{K}\}| \geqslant \alpha\, |B_r(y)|,\quad \alpha\in (0, 1),
 \end{equation}
 \begin{equation}\label{eq3.2}
 \pm \mu^{\pm}_\mathcal{K} \leqslant \epsilon_*\,\mathcal{K},
 \end{equation}
with some $\epsilon_* \in (0, 1)$  to be defined depending only on the data and $\alpha$. We observe that \eqref{eq3.1}, \eqref{eq3.2} imply 
\begin{equation}\label{eq3.3}
|B_r(y)\cap\{\mp u(\cdot, \tau) \geqslant k\}| \geqslant \alpha\, |B_r(y)|,\quad k=(1-\epsilon_*)\,\mathcal{K}.
\end{equation}
Lemma \ref{lem2.4} with $ \mathcal{K}$ replaced by $k\, e^{-s}$, for any $0<s<s_*$ ensures
the existence of $\bar{\epsilon}$, $\epsilon_0$, $\delta_0\in (0, 1)$ depending only on the data and  $\alpha$  such that 
\begin{equation}\label{eq3.4}
\big|B_r(y)\cap\big\{\mp u(\cdot, \tau+\delta_0\,r^{p}\,\Big(\frac{e^s}{k}\Big)^{p-q-1})\geqslant \epsilon_0 k\,e^{-s}\big\}\big|\geqslant \frac{1}{8}\alpha |B_r(y)|,\quad \forall s \in (0,s_*],
\end{equation}
provided that
$$\pm \mu^{\pm}_\mathcal{K}\leqslant \bar{\epsilon}\,ke^{-s_*},$$
which holds by \eqref{eq3.2}, if $\epsilon_*\leqslant \bar{\epsilon}(1-\epsilon_*)e^{-s_*}$. A final bound on $s_*$ will be determined at the end of the proof, while it is relevant only in fixing the upper bound of $\epsilon_*$ in terms of $\bar\epsilon$. \vskip0.2cm \noindent Following \cite{DiB3}, we consider the change of variables and new unknown function
$$w(z, s):=\mp \frac{e^s}{k}\,u\left(y+r\,z, \tau+\delta_0\,r^{p}\,\Big(\frac{e^s}{k}\Big)^{p-q-1}\right).$$
Inequality \eqref{eq3.4} for the function $w$ translates into
$$\big|B_1(0)\cap\big\{w(\cdot, s)\geqslant \epsilon_0\big\}\big|\geqslant \frac{1}{8}\alpha |B_1(0)|,$$
which yields
\begin{equation}\label{eq3.5}
\big|B_4(0)\cap\big\{w(\cdot, s)\geqslant \epsilon_0\big\}\big|\geqslant \frac{1}{4^{N}8}\alpha|B_4(0)|.
\end{equation}
The differentiation, which can be justified in a standard way, gives
\begin{multline}\label{eq3.6}
(|w|^{q-1}w)_{s}= q\,|w|^{q-1}w + \delta_0 (p-q-1) r^{p}\Big(\frac{e^{s}}{k}\Big)^{p-1} (\mp|u|^{q-1} u)_{t} \geqslant \\\geqslant
q\,|w|^{q-1}w +div \bar{\mathbf{A}}(z, s, w, D w),
\end{multline}
where $\bar{\mathbf{A}}$ satisfy the structure inequalities
\begin{equation}\label{eq3.7}
\begin{cases}
\bar{\mathbf{A}}(z, s, w, D w) D w\geqslant \bar{K}_1\,|D w|^{p},\\
|\bar{\mathbf{A}}(z, s, w, D w)|\leqslant \bar{K}_2\,|D w|^{p-1},
\end{cases}
\end{equation}
with $\bar{K}_1=\delta_0(p-q-1)K_1>0$ and $\bar K_2=\delta_0(p-q.1)K_2>0$,
thus both constants only depend on the data of the problem and $\alpha$.

\begin{lemma}\label{lem3.1}
For any $\nu\in (0,1)$ there exist $\epsilon_*$, $j_{*}$, depending only on the data, $\alpha$ and $\nu$ such that
\begin{equation}\label{eq3.8}
|Q^{*}\cap \big\{ w \leqslant \frac{\epsilon_0}{2^{j_{*}}} \big\}| \leqslant \nu |Q^{*}|,
\end{equation}
with $Q^{*}= B_{4}(0)\times (\frac{1}{2}\big(\frac{2^{j_{*}}}{\epsilon_0}\big)^{p-q-1},  \big(\frac{2^{j_{*}}}{\epsilon_0}\big)^{p-q-1})$.
\end{lemma}
\begin{proof}
Using De Giorgi-Poincaré Lemma, see, for example \cite[Lemma2.2, Chapter 2]{DiB3} for the function $w(\cdot, s)$ with $k=k_{j}:=\frac{\varepsilon_0}{2^{j}}$ and $l= k_{j-1}$, $1\leqslant j \leqslant j_{*}$, due to \eqref{eq3.5} we obtain
\begin{equation*}
(k_{j-1}-k_{j}) |A_{k_{j},4}(s)| \leqslant \gamma(\alpha)  \int\limits_{A_{k_{j-1},4}(s)\backslash A_{k_{j},4}(s)}|D w(z, s)| dz\quad \forall s \in(0,s_*],
\end{equation*}
where $A_{k_{j},4}(s):= B_{4}(0)\cap \{w(\cdot, s) < k_{j}\}$. 
Integrating this inequality with respect to $s$, for
\[
s\in\left(\frac{1}{2}k^{1+q-p}_{j_{*}},  k^{1+q-p}_{j_{*}}\right),
\]
and using the H\"{o}lder inequality, we get 
\begin{equation}\label{eq3.9}
k_{j} |A_{j}| \leqslant \gamma(\alpha) \Big(\iint\limits_{A_{j-1}\backslash A_j}\,|D w|^{p} dz\,d s\Big)^{\frac{1}{p}}
|A_{j-1}\backslash A_j|^{1-\frac{1}{p}},
\end{equation}
where 
%$A_{j}:= \int\limits_{\frac{1}{2}k^{1+q-p}_{j_{*}}}^{k^{1+q-p}_{j_{*}}}
%A_{k_{j},4}(s)\,d s$.
\[A_j= Q^* \cap [w<k_j]\,.\]
We define a slightly bigger cylinder $\bar{Q}^*:=B_{6}(0)\times (\frac{1}{4}\big(\frac{2^{j_{*}}}{\epsilon_0}\big)^{p-q-1},  \big(\frac{2^{j_{*}}}{\epsilon_0}\big)^{p-q-1})$.
To estimate the first term on the right-hand side of \eqref{eq3.9}, we use  Lemma \ref{lem2.2}  with $k=k_{j-1}$ for the pair of cylinders $Q^*$ and $\bar{Q}^*$ and $\zeta(z, s)=\zeta_1(z) \zeta_2(s)$, 
\[
\zeta_1\in C^1_0(B_6(0)),\quad \zeta_1=1\ \text{in }B_4(0),\quad 0\leqslant \zeta_1\leqslant 1,\quad
|D \zeta_1|\leqslant \gamma\]
\[
\zeta_2\in C^1(\mathbb{R}_+),\quad \zeta_2=1\ \text{for }s \geqslant \frac{1}{2}k^{1+q-p}_{j_{*}},\quad \zeta_2=0\ \text{for }
s \leqslant  \frac{1}{4}k^{1+q-p}_{j_{*}},
\]
\[
\quad 0\leqslant \zeta_2\leqslant 1,\quad |\zeta'_{2}|\leqslant \gamma k^{p-q-1}_{j_{*}}.
\]
By structure inequalities \eqref{eq3.6} and \eqref{eq3.7} the additional term arises, so we obtain
\begin{multline}\label{eq3.10}
\iint\limits_{A_{j-1}\backslash A_j}\,|D w|^{p} dz\,d s\leqslant
\iint\limits_{\bar{Q}^*\cap\{w\leqslant k_{j-1}\}}\,|D w|^{p}\,\zeta^{p} dz\,ds \leqslant -\gamma \iint\limits_{\bar{Q}^*}|w|^{q-1} w(w-k_{j-1})_-\zeta^p\,dz ds\\+ \gamma \iint\limits_{\bar{Q}^*}\tilde{g}_-(w, k_{j-1})|\zeta'_{2}| dz ds+
\gamma \iint\limits_{\bar{Q}^*}(w-k_{j-1})^{p}_- |D \zeta_1|^{p} dz ds=\gamma \big(I_1+I_2+I_3\big),
\end{multline}
where $\tilde{g}_-(w, k_{j-1})=q\,\int\limits^{(w-k_{j-1})_-}_0 |v-k_{j-1}|^{q-1}\,v\,dv.$ To estimate the first integral on the
right-hand side of \eqref{eq3.10} we note that this term is positive only on the set $\bar{Q}^*\cap\big\{ w\leqslant 0\big\}$. By our choices,
on this set we have
$$-\frac{\epsilon_*}{1-\epsilon_*}\exp\left({\big(\frac{2^{j_{*}}}{\epsilon_0}\big)^{p-q-1}}\right)\leqslant \mp\,\frac{\mu^{\pm}_\mathcal{K}}{k}\exp\left({\big(\frac{2^{j_{*}}}{\epsilon_0}\big)^{p-q-1}}\right)\leqslant w\leqslant 0,$$
and hence
$$-|w|^{q-1} w=(-w)^q\leqslant \Big(\frac{\epsilon_*}{1-\epsilon_*}\Big)^q\,
\exp\left({q\big(\frac{2^{j_{*}}}{\epsilon_0}\big)^{p-q-1}}\right),\quad \text{on}\quad 
\bar{Q}^*\cap\big\{ w\leqslant 0\big\}.$$
So, choosing $\epsilon_*\in (0,\, 2^{-1})$ from the condition
$$\Big(\frac{\epsilon_*}{1-\epsilon_*}\Big)^q\,
\exp\left({q\big(\frac{2^{j_{*}}}{\epsilon_0}\big)^{p-q-1}}\right)\leqslant \Big(\frac{\epsilon_0}{2^{j_*}}\Big)^{p-1},
\quad \text{i.e.}\quad \epsilon_*\leqslant\frac{1}{2}\Big(\frac{\epsilon_0}{2^{j_*}}\Big)^{\frac{p-1}{q}}\,
\exp\left({-\big(\frac{2^{j_{*}}}{\epsilon_0}\big)^{p-q-1}}\right),$$
we estimate $I_1$ as follows
\begin{equation*}
I_1\leqslant \gamma\,k^{p-1}_{j_*}k_j\,|Q^*|\leqslant \gamma k_j^p|Q^*|.
\end{equation*}
Let us estimate $I_2$, by our choice of $\epsilon_*$ and by the fact that $q<p-1$
\begin{align*}
\tilde{g}_-(w, k_{j-1})
&\leqslant q\,k_{j-1}\int\limits^{k_{j-1}}_{w} |v|^{q-1}\,dv\leqslant q\,k_{j-1}\int\limits^{k_{j-1}}_{\mp\,\frac{\mu^{\pm}}{k}\exp\left(\big(\frac{2^{j_{*}}}{\epsilon_0}\big)^{p-q-1}\right)}|v|^{q-1}\,dv\\
&\leqslant\gamma
k_j\int\limits^{k_{j-1}}_{-\frac{\epsilon_*}{1-\epsilon_*}\exp\left(\big(\frac{2^{j_{*}}}{\epsilon_0}\big)^{p-q-1}\right)}|v|^{q-1} dv=
\gamma k_j\int\limits^{k_{j-1}}_0 v^{q-1} dv +\gamma k_j\int\limits^{\frac{\epsilon_*}{1-\epsilon_*}
	\exp\left(\big(\frac{2^{j_{*}}}{\epsilon_0}\big)^{p-q-1}\right)}_0 v^{q-1} dv\\
	&\qquad\quad \leqslant \gamma k^{q+1}_j
+\gamma k_j\,k^{p-1}_{j_*}\leqslant \gamma k^{q+1}_j,
\end{align*}
and hence
\begin{equation*}
I_2\leqslant \gamma\,k^p_j|Q^*|.
\end{equation*}
By our choice of $\epsilon_*$ we also have
$$I_3\leqslant \gamma \Big(k_j \pm \frac{\mu^{\pm}_\mathcal{K}}{k}
\exp\left(\big(\frac{2^{j_{*}}}{\epsilon_0}\big)^{p-q-1}\right)\Big)^p\,|Q^*|\leqslant \gamma (k_j+k^{\frac{p-1}{q}}_{j_*})^p\,|Q^*|\leqslant \gamma k^p_j\,|Q^*|.$$
Therefore, inequalities \eqref{eq3.9} and  \eqref{eq3.10} yield
$$\iint\limits_{A_{j-1}\backslash A_j}\,|D w|^{p} dz\,d s\leqslant \gamma k^p_j\,|Q^*|,$$
and
\begin{equation*}
\bigg(\frac{|A_j|}{|Q^*|}\bigg)^{\frac{p}{p-1}}\leqslant \gamma(\alpha)\frac{|A_{j-1}\backslash A_j|}{|Q^*|}.
\end{equation*}
Summing up these inequalities in $j$, $1\leqslant j\leqslant j_{*}$, we conclude that
\begin{equation*}
j_{*}^{\frac{p-1}{p}}\,|A_{j_{*}}|\leqslant \gamma(\alpha) |Q^{*}|,
\end{equation*}
choosing $j_{*}$ by the condition
\begin{equation*}
j_{*}^{-\frac{p-1}{p}} \gamma(\alpha) \leqslant \nu,
\end{equation*}
we arrive at the required \eqref{eq3.8}, which proves Lemma \ref{lem3.1}.
\end{proof}
\noindent Use De Giorgi type Lemma \ref{lem2.8}, discarding its alternative thanks to the sign of $w$, estimating the additional term in \eqref{eq2.2} arising by the presence of $|w|^{q-1} w$ on the right-hand side of \eqref{eq3.6} similarly to $I_1$, and   taking into account \eqref{eq3.8} we obtain
\begin{equation*}
w(z, s) \geqslant k_{j_{*}+1},\quad z \in B_{2}(0),
\end{equation*}
for all $\frac{3}{4}k^{1+q-p}_{j_{*}} \leqslant s \leqslant k^{1+q-p}_{j_{*}}$.
We observe that
	the upper bound $s_*= k^{1+q-p}_{j_{*}} $ for $s$ depends solely on $j_*$,
	thus on the data.
The inequality above, translates in the following inequality for $u$,
\begin{equation}\label{eq3.11}
\mp\,u(x,t) \geqslant \mathcal{K}\,\frac{\epsilon_0(1-\epsilon_*)}{2^{j_*+1}} \exp\left({-(\frac{2^{j_{*}}}{\epsilon_0})^{p-q-1}}\right):=\sigma_0\,
\mathcal{K},\quad x \in B_{2r}(y),
\end{equation}
for all 
\begin{equation}\label{eq3.12}
\tau+\delta_0 r^{p} \bigg(\dfrac{\exp\left({\frac{3}{4}(\frac{2^{j_{*}}}{\epsilon_0})^{p-q-1}}\right)}{(1-\epsilon_*)\mathcal{K}}\bigg)^{p-q-1}\leqslant t \leqslant \tau +\delta_0 r^{p} \bigg(\dfrac{\exp\left({(\frac{2^{j_{*}}}{\epsilon_0})^{p-q-1}}\right)}{(1-\epsilon_*)\mathcal{K}}\bigg)^{p-q-1},
\end{equation}
which proves Theorem \ref{th1.1} with $B=\delta_0\,\bigg(\dfrac{\exp\left({(\frac{2^{j_{*}}}{\epsilon_0})^{p-q-1}}\right)}{1-\epsilon_*}\bigg)^{p-q-1}$.

\section{Refined Expansion of Positivity}
\noindent In this section we consider $u$ to be a local weak sub (super)-solution to~\eqref{eq1.1} which is locally bounded from above (below). 
In order to define $\mu^\pm$, we fix $(y, \tau)\in \Omega_T$, $B>1$, $\mathcal{K}> 0$  and $\alpha\in (0,1)$ such that the
following is satisfied,
\begin{equation}\label{eq4.1}
	\big|B_r(y)\cap\big\{\mp u(\cdot, \tau)\geqslant \mathcal{K}\big\}\big|\geqslant \alpha\,|B_r(y)|.
\end{equation}
Consider the cylinder
$$Q^+_{8 r, B\, (\alpha^d\mathcal{K})^{q-p+1} r^{p}}(y, \tau):=B_{8r}(y)\times(\tau, \tau +B\, (\alpha^d \mathcal{K})^{q-p+1} r^{p})\subset \Omega_T,$$ 
and assume that $\mu^+_{\alpha^d \mathcal{K}}$ and $\mu^-_{\alpha^d \mathcal{K}}$ are numbers respecting
\begin{equation*}
\mu^+_{\alpha^d \mathcal{K}}\geqslant \bigg( \sup\limits_{Q^+_{8 r, B(\alpha^d \mathcal{K})^{q-p+1} r^{p}}(y, \tau)} u\, \bigg) \quad \quad \bigg(\mu^-_{\alpha^d \mathcal{K}}\leqslant \inf\limits_{Q^+_{8 r, B\, (\alpha^d\mathcal{K})^{q-p+1} r^{p}}(y, \tau)} u\bigg).
\end{equation*}
Observe that $\mu^\pm_{\alpha^d\mathcal{K}}$ depend on $B,\mathcal K$ and $\alpha$.
We can now state and prove the following improved version of the Expansion of Positivity.

\begin{theorem}\label{th4.1}
Let $u$ be a locally bounded from above (below), local, weak sub (super)-solution to \eqref{eq1.1},\eqref{eq1.2} in $\Omega_T$  
and assume that for some $\alpha\in(0,1)$, \eqref{eq4.1} holds.
Then, there exist numbers  $B$, $d>\max\{1,\frac1q\}$, $\epsilon_*$, $\sigma_0 \in (0, 1)$ depending only on the known data
such that if
\begin{equation}\label{eq4.2}
\pm \mu^{\pm}_{\alpha^d \mathcal{K}}\leqslant \epsilon_*\,\alpha^d\,\mathcal{K},
\end{equation}
then
\begin{equation}\label{eq4.3}
\mp\,u(x, t)\geqslant \sigma_0\,\alpha^d\,\mathcal{K},\quad x\in B_{2r}(y),
\end{equation}
for all time levels 
\begin{equation}\label{eq4.4}
t\in \left(\tau +\frac{1}{2} B\,\big(\alpha^d \mathcal{K}\big)^{q-p+1}\,r^{p}, \tau +B\,\big(\alpha^d\,\mathcal{K}\big)^{q-p+1}\,r^{p}\right),
\end{equation}
provided that 
 $Q^+_{8 r, B(\alpha^d\mathcal{K})^{q-p+1}\,r^{p}}(y, \tau)\subset \Omega_T.$
\end{theorem}

\begin{remark}
Theorem \ref{th4.1} improves Theorem \ref{th1.1}  in that the functional dependence of the  parameter $\sigma_0$ on the parameter $\alpha$
is power-like as opposed to an exponential form, as in \eqref{eq1.5} of Theorem \ref{th1.1}.
\end{remark}

\subsection{Proof of Theorem \ref{th4.1}}
By Lemma \ref{lem2.4} inequality \eqref{eq4.1} ensures the existence of positive numbers 
$\epsilon$, $\bar{\epsilon} \geqslant \dfrac{\alpha^{1/q}}{\gamma}$
and $\delta\geqslant \frac{1}{\gamma}\,\alpha^{1+p}$ such that
\begin{equation}\label{eq4.5}
|B_r(y)\cap\big\{\mp u(\cdot, t)\geqslant \epsilon\,\mathcal{K}\big\}|\geqslant \frac{1}{8}\alpha |B_r(y)|,
\end{equation}
for all $t\in (\tau, \tau+\delta \mathcal{K}^{q-p+1}\,r^p)$, provided that 
$$\pm \mu^{\pm}_{\alpha^d \mathcal{K}}\leqslant \bar{\epsilon}\,\mathcal{K}.$$
 Set
$$Q:=B_r(y)\times \left(\tau+\frac{1}{2}\delta \mathcal{K}^{q-p+1}\,r^p, \tau +\delta \mathcal{K}^{q-p+1}\,r^p\right),\quad
Q':=B_{2 r}(y)\times \left(\tau, \tau+\delta \mathcal{K}^{q-p+1}\,r^p\right)$$
and write down the local energy estimate \eqref{eq2.2} for the pair of cylinders $Q$ and $Q'$, for the function $(u\pm \mathcal{K})_{\pm}$
with a cutoff function $\zeta$ which equals one in $Q$, vanishes on the parabolic boundary of $Q'$ and such that
$$|\zeta_t|\leqslant \frac{\gamma}{\delta r^p}\mathcal{K}^{p-q-1},\quad |D \zeta|\leqslant \frac{\gamma}{r}.$$
We obtain
\begin{equation*}
\iint\limits_{Q'\cap\{\mp u\leqslant \mathcal{K}\}}|D u|^p\zeta^p\,dx dt\leqslant \gamma \iint\limits_{Q'}
\tilde{g}_{\pm}(u, \mathcal{K}) |\zeta_t|\,dx dt+\gamma \iint\limits_{Q'}(u \pm \mathcal{K})^p_{\pm} |D \zeta|^p dx dt,
\end{equation*}
where $\tilde{g}_{\pm}(u, \mathcal{K})=q\int\limits^{(u\pm \mathcal{K})_{\pm}}_0 |\mathcal{K}-z|^{q-1}\,z\,dz.$ We estimate the first term of the previous inequality using \eqref{eq4.2}
$$\tilde{g}_{\pm}(u, \mathcal{K})\leqslant \gamma\,\mathcal{K}^{q+1},$$
we obtain
\begin{equation}\label{eq4.6}
\iint\limits_{Q\cap\{\mp u\leqslant \mathcal{K}\}}|D u|^p\,dx dt\leqslant \frac{\gamma\mathcal{K}^p}{\delta\, r^p}|Q|. 
\end{equation}
From \eqref{eq4.5} and \eqref{eq4.6} it follows that there exists a time level 
\begin{equation}\label{eq:timelevel}
t_0\in \left(\tau+\frac{1}{2}\delta \mathcal{K}^{q-p+1} r^p, \,
\tau +\delta \mathcal{K}^{q-p+1} r^p\right )
\end{equation}
such that
\begin{equation}\label{eq4.7}
\int\limits_{B_r(y)\times\{t_0\}}|D (u\pm \mathcal{K})_{\pm}|\,dx\leqslant \frac{\gamma}{\alpha^{\frac{p+1}{p}}} \mathcal{K} r^{N-1},\quad
|B_r(y)\cap\big\{\mp u(\cdot, t_0)\geqslant \frac{\alpha^{1/q}}{\gamma}\,\mathcal{K}\big\}|\geqslant \frac{1}{8}\alpha |B_r(y)|,
\end{equation}
provided that
\begin{equation}\label{eq4.8}
\pm \mu^{\pm}_{\alpha^d \mathcal{K}}\leqslant \frac{\alpha^{1/q}}{\gamma} \mathcal{K}.
\end{equation}
 The local clustering lemma \cite[Lemma 3.1, Chapter 2]{DiB3}   ensures the existence of $\bar{y}\in B_r(y)$
and $\bar{\epsilon}'\in (0, 1)$ depending only on the data such that
\begin{equation}\label{eq4.9}
\left|B_{\bar{r}}(\bar{y})\cap\left\{\mp u(\cdot, t_0)\geqslant \frac{\alpha^{1/q}}{2\gamma}\,\mathcal{K}\right\}\right|\geqslant \frac{1}{2}|B_{\bar{r}}(\bar{y})|,
\quad \bar{r}=\bar{\epsilon}'\,\alpha^{\frac{3p+1}{p}+\frac1q}\,r,
\end{equation}
provided that \eqref{eq4.8} holds.  By Theorem \ref{th1.1} (in fact, instead of \eqref{eq1.3} we only need condition \eqref{eq4.9},
see condition \eqref{eq3.3} ) there exist $\bar{B} >1$, $\bar{\epsilon}_*$, $\bar{\sigma}_0\in (0, 1)$ such that
\begin{equation*}
\mp u(x, t)\geqslant \frac{\alpha^{1/q}}{2\gamma} \bar{\sigma}_0\,\mathcal{K},\quad x\in B_{2\bar{r}}(\bar{y}),
\end{equation*}
for all
\begin{equation*}
t_0+\frac{1}{2}\bar{B}\Big(\frac{\alpha^{1/q}}{2\gamma}\mathcal{K}\Big)^{q-p+1} \bar{r}^p\leqslant t\leqslant    
t_0+\bar{B}\Big(\frac{\alpha^{1/q}}{2\gamma}\mathcal{K}\Big)^{q-p+1} \bar{r}^p:=t_1,
\end{equation*}
provided that
$$\pm \mu^{\pm}_{\alpha^d \mathcal{K}}\leqslant \frac{\alpha^{1/q}}{2\gamma} \bar{\epsilon}_*\,\mathcal{K}.$$
Repeating the previous arguments  we obtain
\begin{equation}\label{eq4.10}
\mp u(x, t)\geqslant \frac{\alpha^{1/q}}{2\gamma} \bar{\sigma}^j_0\,\mathcal{K},\quad x\in B_{2^j\bar{r}}(\bar{y}),
\end{equation}
for all 
\begin{equation}\label{eq4.11}
t_{j-1}+\frac{1}{2}\bar{B}\Big(\frac{\alpha^{1/q}}{2\gamma}\bar{\sigma}^{j-1}_0\,\mathcal{K}\Big)^{q-p+1}(2^{j-1}\bar{r})^p\leqslant t\leqslant
t_{j-1}+\bar{B}\Big(\frac{\alpha^{1/q}}{2\gamma}\bar{\sigma}^{j-1}_0\,\mathcal{K}\Big)^{q-p+1}(2^{j-1}\bar{r})^p:=t_j,
\end{equation}
provided that
\begin{equation}\label{eq4.12}
\pm \mu^{\pm}_{\alpha^d \mathcal{K}}\leqslant \frac{\alpha^{1/q}}{2\gamma}\bar{\sigma}^{j-1}_0\, \bar{\epsilon}_*\,\mathcal{K}.
\end{equation}
Choosing $j$ as the minimum integer such that 
%$2^j\bar{\epsilon}'\,\alpha^{\frac{3p+1}{p}+\frac1q}=2$
$2^j\bar r\geq 5r$, we get $B_{4r}(y)\subset B_{5r}(\bar y)\subset B_{2^j\bar{r}}(\bar{y})$.
In particular,
\[
j\leq \log_2(5)+\log_2\left(\frac1{\bar\epsilon'}\right)+\log_2\left(\frac1\alpha\right)\overline\gamma+1
\]
with $\overline\gamma=3+\frac1p+\frac1q$.
This means that parameter $\bar\sigma_0$ can be estimated as
\[
\bar\sigma_0^j\geq C'\,\alpha^{-\log_2(\bar\sigma_0)\overline\gamma}
\]
for some constant $C'$ (depending on $\bar\epsilon'$).
Therefore \eqref{eq4.10}
can be re-written as
\begin{equation}\label{eq4.10_2}
	\mp u(x, t)\geqslant \frac{\alpha^{d}}{\gamma}\mathcal{K},\quad x\in B_{2^j\bar{r}}(\bar{y}),
\end{equation}
for a different constant $\gamma>1$ and $d>\frac1q$.
We consider the level $M=\frac{\alpha^{d}}{\gamma}\mathcal K$, then from 
\eqref{eq4.10_2} and Lemma \ref{lem2.9} applied at $B_{4r}(y)$,
we obtain 
that there exists $\epsilon\in(0,1)$ such that
\[
\mp u\geq \frac{1}{4}\epsilon M\geq \frac{1}{4}C_1 \alpha^d \mathcal K\qquad 
\text{on } B_{2r}(y)\ \text{for }t\in \left[t_j,\, t_j+\hat{B}M^{q-p+1}(4r)^p\right],
\] for a number $\hat{B}$ that can be chosen arbitrarily big, and $\epsilon$ depends on it.
From \eqref{eq:timelevel} and \eqref{eq4.11} we get
\begin{align*}
t_j-t_0&\leq2\bar BM^{q-p+1}(5r)^p\\
t_0-\tau&\leq \delta\mathcal K^{q-p+1}r^p\leq (\alpha^d\mathcal K)^{q-p+1}r^p
\end{align*}
thus we have
\[
t_j\leq \tau+\gamma_1(\alpha^d\mathcal K)^{q-p+1}r^p
\]
with $\gamma_1$ only depending on the data,
and to conclude we take $B\geq 2\gamma_1$ and
$\hat B$ such that
        \[\hat{B}\, 4^p\gamma^{p-q-1} \geq B.\]

%and recalling the definition of $\bar{r}$ and the time level $t_0$, 
%from \eqref{eq4.10}-\eqref{eq4.12} we arrive at the required \eqref{eq4.2}-\eqref{eq4.4} with $B$, $d>1$ and $\sigma_0$, $\epsilon_*\in (0, 1)$
%depending only on the data, which completes the proof of Theorem~\ref{th4.1}.

\section{The Weak Harnack Inequality}
\noindent First we prove Theorem \ref{th1.2} under the assumptions $0<q<p-1$ and
\begin{equation}\label{eq5.1}
\pm \mu^{\pm}_{o}\leqslant \epsilon_*\,\mathcal{I},
\end{equation}
where $\epsilon_*\in (0, 1)$ to be chosen depending only on the data. 

\subsection{Proof of \eqref{eq1.9} Under Alternatives}
\label{sec: hot and cold}
We assume that one of the following alternative cases are possible:
either there exist a time level $\bar{t}\in (\tau, \tau + \mathcal{I}^{q-p+1}\,r^p)$ and a number $n_0\geqslant 1$ such that
\begin{equation}\label{eq5.2}
|B_{4r}(y)\cap\big\{\mp u(\cdot, \bar{t}) \geqslant n_0\,\mathcal{I}\big\}|\geqslant \frac{1}{2 n^{\frac{1}{d}}_0}\,|B_{4r}(y)|,
\end{equation}
or for all $t\in (\tau, \tau +\mathcal{I}^{q-p+1}\,r^p)$ and all $n\geqslant 1$ \eqref{eq5.2} is violated, i. e.
\begin{equation}\label{eq5.3}
|B_{4r}(y)\cap\big\{\mp u(\cdot, t) \geqslant n\,\mathcal{I}\big\}|\leqslant \frac{1}{2 n^{\frac{1}{d}}}\,|B_{4r}(y)|.
\end{equation}
Here $d>1$ is a constant defined in Theorem \ref{th4.1}. 

\subsection{First Alternative}

If \eqref{eq5.2} holds, then  by Theorem \ref{th4.1} with $\alpha=n^{-\frac{1}{d}}_0/2$ and \eqref{eq5.1} we obtain
\begin{equation}\label{eq5.4}
\mp u(x, t)\geqslant \bar{\sigma}_1\,\mathcal{I},\quad x\in  B_{4r}(y),
\end{equation}
for all
\begin{equation}\label{eq5.5}
t\in\left (\bar t +\frac{1}{2} \bar{B}_1 \mathcal{I}^{q-p+1} r^p, \bar t+\bar{B}_1 \mathcal{I}^{q-p+1} r^p\right),
\end{equation}
with some $\bar{\sigma}_1\in (0, 1)$, $\bar{B}_1 >1$ depending only on the data, provided that \eqref{eq5.1} holds with $\epsilon_*$ small enough.

\subsection{Second Alternative, Auxiliary Proposition}

Let now condition \eqref{eq5.3} hold. In what follows instead of condition \eqref{eq5.1} we will assume a more general assumption, namely, we 
assume that with some $\mathcal{E}>0$ there holds
\begin{equation}\label{eq5.6}
\pm \mu^{\pm}_o\leqslant \mathcal{E}\,\mathcal{I}.
\end{equation}
Note that in this case 
\begin{equation}\label{eq5.7}
\mp u+(\mathcal{E}+1)\mathcal{I}\geqslant \mp \mu^{\pm}_o+(\mathcal{E}+1)\mathcal{I}\geqslant \mathcal{I}>0.
\end{equation}
Set  $\beta=\frac{1}{2 d},$
calculations give
\begin{multline}\label{eq5.8}
\int\limits_{B_{4r}(y)}\big(\mp u(x, t) +(\mathcal{E}+1)\mathcal{I}\big)^\beta\,dx=\beta\int\limits^\infty_0 s^{\beta-1}|B_{4r}(y)\cap\big\{\mp u(\cdot, t)+(\mathcal{E}+1)\mathcal{I}\geqslant s\big\}|\,ds\\\leqslant ((\mathcal{E}+2)\mathcal{I})^\beta |B_{4r}(y)|+\beta\,\int\limits^\infty_{(\mathcal{E}+2)\mathcal{I}} s^{\beta-1}|B_{4r}(y)\cap\big\{\mp u(\cdot, t)+(\mathcal{E}+1)\mathcal{I}\geqslant s\big\}|\,ds\\= ((\mathcal{E}+2)\mathcal{I})^\beta |B_{4r}(y)|+\beta\,\mathcal{I}^\beta\,\int\limits^\infty_{1} (s+\mathcal{E}+1)^{\beta-1}|B_{4r}(y)\cap\big\{\mp u(\cdot, t)\geqslant s\mathcal{I}\big\}|\,ds\\\leqslant
((\mathcal{E}+2)\mathcal{I})^\beta |B_{4r}(y)|+\beta\,(\mathcal{E}+2)^\beta\mathcal{I}^\beta\,\int\limits^\infty_{1} s^{\beta-1}|B_{4r}(y)\cap\big\{\mp u(\cdot, t)\geqslant s\mathcal{I}\big\}|\,ds\\\leqslant
((\mathcal{E}+2)\mathcal{I})^\beta |B_{4r}(y)|\Big[1+\frac{\beta}{2}\int\limits^\infty_{1} s^{\beta-\frac{1}{d}-1}\,ds\Big]\leqslant 2\,((\mathcal{E}+2)\mathcal{I})^\beta\,|B_{4r}(y)|,
\end{multline}
for all $t\in (\tau, \tau+\mathcal{I}^{q-p+1} r^p)$.
Observe that $\beta<q$ because from Theorem \ref{th4.1} follows that $d\geq\frac1q$.

Now we will prove the following statement
\begin{propo}\label{pr5.1}
Let  \eqref{eq5.6} and \eqref{eq5.8} hold, then there exist $\delta$,  $\epsilon \in (0, \frac{1}{\gamma(\mathcal{E}+1)^\gamma})$  such that
\begin{equation}\label{eq5.9}
|B_{2r}(y)\cap\{\pm(\mu^{\pm}_o-u(\cdot, t'))\geqslant \epsilon\,\mathcal{I}\}|\geqslant \frac{1}{\gamma(\mathcal{E}+1)^\gamma}|B_{2 r}(y)|,
\end{equation}
for some time level $t'\in (\tau, \tau +\delta \mathcal{I}^{q-p+1} r^p)$.
\end{propo}

\subsection{Proof of Proposition \ref{pr5.1}}

\subsubsection{A Reverse H\"{o}lder Inequality}

The further proof of Proposition \ref{pr5.1} consists of several lemmas.

\begin{lemma}\label{lem5.1}
The following inequality holds
\begin{equation}\label{eq5.10}
\fint\limits^{\tau+\mathcal{I}^{q-p+1} r^p}_{\tau}\fint\limits_{B_{3r}(y)}\big(\mp u+(\mathcal{E}+1)\mathcal{I}\big)^{p-1-q+\beta\frac{N+p}{N}}\,dx dt\leqslant \gamma(\mathcal{E}+1)^\gamma\,\mathcal{I}^{p-1-q+\beta\frac{N+p}{N}}.
\end{equation}
\end{lemma}
\begin{proof}
For any $3r\leqslant s <\rho\leqslant  4r$ define  a piecewise smooth cutoff function $\zeta(x)$ such that $\zeta(x)\in C^1_0(B_{\rho}(y))$, 
\[
\zeta(x)=1\text{ in }B_{s}(y),\quad 0\leqslant \zeta\leqslant 1\text{ and }|D\zeta(x)|\leqslant \frac{1}{\rho-s}.
\]
By the Sobolev embedding theorem,
using \eqref{eq5.8} we obtain
\begin{multline}\label{eq5.11}
\int\limits^{\tau+\mathcal{I}^{q-p+1} r^p}_{\tau}\int\limits_{B_{s}(y)}\big(\mp u+(\mathcal{E}+1)\mathcal{I}\big)^{p-1-q+\beta\frac{N+p}{N}}\,dx dt
\\\leqslant\gamma \bigg(\sup\limits_{\tau\leqslant t\leqslant \tau+\mathcal{I}^{q-p+1} r^p}\int\limits_{B_{\rho}(y)}(\mp u+(\mathcal{E}+1)\mathcal{I})^\beta\,dx
\bigg)^{\frac{p}{N}}\times\\\times \int\limits^{\tau+\mathcal{I}^{q-p+1} r^p}_{\tau}\int\limits_{B_{\rho}(y)}\big|D\Big[\big(\mp u+(\mathcal{E}+1)\mathcal{I}\big)^{\frac{p-1-q+\beta}{p}}\zeta\Big]\big|^p\,dx dt
 \\\leqslant\gamma (\mathcal{E}+1)^\gamma\, r^p\,\mathcal{I}^{\beta\frac{p}{N}}\int\limits^{\tau+\mathcal{I}^{q-p+1} r^p}_{\tau}\int\limits_{B_{\rho}(y)}\big|D\Big[\big(\mp u+(\mathcal{E}+1)\mathcal{I}\big)^{\frac{p-1-q+\beta}{p}}\zeta\Big]\big|^p\,dx dt.
\end{multline}
To estimate the integral on the right-hand side of \eqref{eq5.11} we use Lemma \ref{lem2.3} and obtain
\begin{multline*}
\int\limits^{\tau+\mathcal{I}^{q-p+1} r^p}_{\tau}\int\limits_{B_{\rho}(y)}\big|D\Big[\big(\mp u+(\mathcal{E}+1)\mathcal{I}\big)^{\frac{p-1-q+\beta}{p}}\zeta\Big]\big|^p\,dx dt \leqslant\\\leqslant \gamma \sup\limits_{\tau\leqslant t\leqslant \tau+\mathcal{I}^{q-p+1} r^p}\int\limits_{B_{\rho}(y)}\int\limits^{\mp u}_{\mp \mu^{\pm}_o}\frac{|z|^{q-1}}{(z+(\mathcal{E}+1)\mathcal{I})^{q-\beta}}\,dz\,dx+\\+\frac{\gamma}{(\rho-s)^p}
\int\limits^{\tau+\mathcal{I}^{q-p+1} r^p}_{\tau}\int\limits_{B_{\rho}(y)}(\mp u+(\mathcal{E}+1)\mathcal{I})^{p-1-q+\beta} dx dt.
\end{multline*}
Let us estimate the first term on the right-hand side of this inequality. Using \eqref{eq5.6} we obtain
\begin{multline}\label{eq5.12}
\int\limits^{\mp u}_{\mp \mu^{\pm}_o}\frac{|z|^{q-1}}{(z +(\mathcal{E}+1)\mathcal{I})^{q-\beta}}\,dz\leqslant 
\int\limits^{\mp u+\mathcal{E}\mathcal{I}}_{-\mathcal{E} \mathcal{I}}\frac{|z|^{q-1}}{(z+(\mathcal{E}+1)\mathcal{I})^{q-\beta}}\,dz
\leqslant\\\leqslant  \int\limits^{\mathcal{E} \mathcal{I}}_0\frac{z^{q-1}}{((\mathcal{E}+1)\mathcal{I}-z)^{q-\beta}}\,dz+\int\limits^{\mp u+\mathcal{E}\mathcal{I}}_{0}z^{\beta-1}\,dz
\leqslant \frac{1}{\mathcal{I}^{q-\beta}}\int\limits^{\mathcal{E} \mathcal{I}}_0 z^{q-1}\,dz+\int\limits^{\mp u+\mathcal{E} \mathcal{I}}_{0}z^{\beta-1}\,dz\leqslant\\
\leqslant \frac{\mathcal{E}^q}{q}\mathcal{I}^\beta+
\frac{1}{\beta}(\mp u+\mathcal{E} \mathcal{I})^\beta \leqslant \gamma (\mathcal{E}+1)^\gamma\,(\mp u+(\mathcal{E}+1)\mathcal{I})^\beta,
\end{multline}
and hence, by \eqref{eq5.8}
\begin{multline*}
\int\limits^{\tau+\mathcal{I}^{q-p+1} r^p}_{\tau}\int\limits_{B_{\rho}(y)}\big|D\Big[\big(\mp u+(\mathcal{E}+1)\mathcal{I}\big)^{\frac{p-1-q+\beta}{p}}\zeta\Big]\big|^p\,dx dt \leqslant\\\leqslant \gamma (\mathcal{E}+1)^\gamma\,\mathcal{I}^\beta |B_{4r}(y)|+\frac{\gamma}{(\rho-s)^p}\int\limits^{\tau+\mathcal{I}^{q-p+1} r^p}_{\tau}\int\limits_{B_{\rho}(y)}(\mp u+(\mathcal{E}+1)\mathcal{I})^{p-1-q+\beta} dx dt.
\end{multline*}
Finally, by the Young inequality \eqref{eq5.11} yields
\begin{multline*}
\fint\limits^{\tau+\mathcal{I}^{q-p+1} r^p}_{\tau}\fint\limits_{B_{s}(y)}\big(\mp u+(\mathcal{E}+1)\mathcal{I}\big)^{p-1-q+\beta\frac{N+p}{N}}\,dx dt
\leqslant \gamma(\mathcal{E}+1)^\gamma \mathcal{I}^{p-1-q+\beta \frac{N+p}{N}}+\\+\frac{\gamma (\mathcal{E}+1)^\gamma r^p}{(\rho-s)^p}\,\mathcal{I}^{\beta\frac{p}{N}}\,\fint\limits^{\tau+\mathcal{I}^{q-p+1} r^p}_{\tau}\fint\limits_{B_{\rho}(y)}(\mp u+(\mathcal{E}+1)\mathcal{I})^{p-1-q+\beta} dx dt\leqslant\\\leqslant
\frac{1}{2}\fint\limits^{\tau+\mathcal{I}^{q-p+1} r^p}_{\tau}\fint\limits_{B_{\rho}(y)}(\mp u+(\mathcal{E}+1)\mathcal{I})^{p-1-q+\beta\frac{N+p}{N}} dx dt+\\+
\gamma(\mathcal{E}+1)^\gamma \mathcal{I}^{p-1-q+\beta\frac{N+p}{N}}\bigg[1+\Big(\frac{r}{\rho-s}\Big)^{\frac{N}{\beta}(p-1-q+\beta\frac{N+p}{N})}\bigg],
\end{multline*}
which by iteration implies the required \eqref{eq5.10}, this completes the proof of the lemma.
\end{proof}

\begin{lemma}\label{lem5.2}
For all $s$ in the range
\begin{equation}\label{eq5.13}
p-1-q< s <p-1 +q\frac{p}{N},
\end{equation}
the following inequalities hold
\begin{equation}\label{eq5.14}
\fint\limits^{\tau+(\frac{3}{4})^p \mathcal{I}^{q-p+1} r^p}_\tau \fint\limits_{B_{\frac 94r}(y)}(\mp u+(\mathcal{E}+1)\mathcal{I})^s\,dx dt\leqslant \gamma (\mathcal{E}+1)^\gamma\, \mathcal{I}^s.
\end{equation}
\end{lemma}
\begin{proof}
Fix $n$ so large that
$$\beta':=(s+1+q-p)\Big(\frac{N}{N+p}\Big)^{n+1}\leqslant \beta,$$
note that by our choice of $s$
$$\beta'>0,\quad \text{and}\quad \beta'\, \Big(\frac{N+p}{N}\Big)^j<q,\quad j=1, ..., n,$$
and for $j=0, ..., n$ define
$$\beta_j:=p-1-q+\beta'\,\Big(\frac{N+p}{N}\Big)^{j+1}\quad \Rightarrow\quad  \beta_0\leqslant p-1-q+\beta\frac{N+p}{N},\quad \beta_n=s,$$
and set
\[
h_j:=1-\frac{1}{4}\cdot\frac{1-2^{-j}}{1-2^{-n}},\quad B_j:=B_{3 r h_j }(y),\quad I_j:=(\tau, \tau +\mathcal{I}^{q-p+1}\,(r h_j)^p),\quad Q_j:=B_j\times I_j,
\]
and for $j=1, ..., n$ define a piecewise smooth, test functions $\zeta_j$ such that
\[
\zeta_j=1\text{ in }Q_{j},\quad \zeta_j=0\text{ on }\partial Q_{j-1}\backslash (B_{j-1}\times\{\tau\}),\quad 0\leqslant \zeta_j \leqslant 1
\]
and such that 
\[
\big|\frac{\partial \zeta_j}{\partial t}\big|\leqslant \frac{\gamma 2^{jp}}{r^p}\mathcal{I}^{p-1-q},\quad |D \zeta_j|\leqslant \frac{\gamma 2^{j}}{r}.
\]

By the Sobolev embedding theorem we obtain for any $1\leqslant j \leqslant n$
\begin{multline}\label{eq5.15}
\fint\limits_{I_j}\fint\limits_{B_j}(\mp u+(\mathcal{E}+1)\mathcal{I})^{\beta_j}\,dx dt\leqslant \gamma \,r^p\,\Big(\sup\limits_{t\in I_{j-1}}\fint\limits_{B_{j-1}}(\mp u+(\mathcal{E}+1)\mathcal{I})^{\beta' (\frac{N+p}{N})^{j}}\zeta^p_{j}\,dx\Big)^{\frac{p}{N}}\times\\\times\fint\limits_{I_{j-1}}\fint\limits_{B_{j-1}}
\big|D\big[(\mp u+(\mathcal{E}+1)\mathcal{I})^{\frac{\beta_{j-1}}{p}}\zeta_j\big]\big|^p\,dxdt.
\end{multline}
We apply Lemma \ref{lem2.3} with $\delta=(\mathcal E+1)\mathcal I$ and $\epsilon=q-\beta'(\frac{N+p}{N})^j$,
\begin{equation}\label{eq5.16}
\begin{split}
\sup\limits_{t\in I_{j-1}}\int\limits_{B_{j-1}}\int\limits^{\mp u}_{\mp \mu^{\pm}_o}
\frac{|z|^{q-1}\,dz}{(z+(\mathcal{E}+1)\mathcal{I})^{q-\beta' (\frac{N+p}{N})^{j}}}
&\zeta^p_{j}\,dx
+
\iint\limits_{Q_{j-1}}\big|D\big[(\mp u+(\mathcal{E}+1)\mathcal{I})^{\frac{\beta_{j-1}}{p}}\zeta_j\big]\big|^p\,dxdt\\
&\leqslant
\frac{\gamma 2^{j\gamma}}{r^p}\mathcal{I}^{p-1-q}\iint\limits_{Q_{j-1}}\int\limits^{\mp u}_{\mp \mu^{\pm}_o}\frac{|z|^{q-1}\,dz}{(z+(\mathcal{E}+1)\mathcal{I})^{q-\beta' (\frac{N+p}{N})^{j}}}\\
&\qquad \quad +\frac{\gamma 2^{j\gamma}}{r^p}\iint\limits_{Q_{j-1}}(\mp u+(\mathcal{E}+1)\mathcal{I})^{\beta_{j-1}}\,dx dt.
\end{split}
\end{equation}

We need to estimate the terms on the left and right-hand side of \eqref{eq5.16}. Similarly to \eqref{eq5.12} we have
\begin{equation*}
\int\limits^{\mp u}_{\mp \mu^{\pm}_o}\frac{|z|^{q-1}\,dz}{(z +(\mathcal{E}+1)\mathcal{I})^{q-\beta' (\frac{N+p}{N})^{j}}}\leqslant \gamma (\mathcal{E}+1)^\gamma\,(\mp u+(\mathcal{E}+1)\mathcal{I})^{\beta' (\frac{N+p}{N})^{j}},
\end{equation*}
and hence
\begin{multline}\label{eq5.17}
\frac{\gamma 2^{j\gamma}}{r^p}\mathcal{I}^{p-1-q}\iint\limits_{Q_{j-1}}\int\limits^{\mp u}_{\mp \mu^{\pm}_o}\frac{|z|^{q-1}\,dz}{(z +(\mathcal{E}+1)\mathcal{I})^{q-\beta' (\frac{N+p}{N})^{j}}}\leqslant\\\leqslant \frac{\gamma (\mathcal{E}+1)^\gamma 2^{j\gamma}}{r^p}\iint\limits_{Q_{j-1}}(\mp u+(\mathcal{E}+1)\mathcal{I})^{\beta_{j-1}}\,dx dt.
\end{multline}
Now we will estimate the first term on the left-hand side of \eqref{eq5.16}. 

\textbf{Claim.}\quad There holds
\begin{multline}\label{eq5.18}
\int\limits^{\mp u}_{\mp \mu^{\pm}_o}\frac{|z|^{q-1}\,dz}{(z +(\mathcal{E}+1)\mathcal{I})^{q-\beta' (\frac{N+p}{N})^{j}}} \\
\geqslant\frac{\gamma^{j+1}}{(\mathcal{E}+1)^\gamma} (\mp u+(\mathcal{E}+1)\mathcal{I})^{\beta' (\frac{N+p}{N})^j}-\gamma^{j+1}(\mathcal{E}+1)^\gamma \mathcal{I}^{\beta'(\frac{N+p}{N})^j}.
\end{multline}

If $0<q\leqslant 1$ we use the inequality 
$$|z|\leqslant\max\{1, \mathcal{E}\}(z+(\mathcal{E}+1)\mathcal{I}), \quad \text{for} \quad \mp \mu^{\pm}_o \leqslant z \leqslant \mp u.$$
We obtain, 
\begin{multline}\label{eqnuova}
\int\limits^{\mp u}_{\mp \mu^{\pm}_o}\frac{|z|^{q-1}\,dz}{(z+(\mathcal{E}+1)\mathcal{I})^{q-\beta' (\frac{N+p}{N})^{j}}}\geqslant 
(\mathcal{E}+1)^{-\gamma}\,\int\limits^{\mp u}_{\min(\mp \mu^{\pm}_o, 0)}(z+(\mathcal{E}+1)\mathcal{I})^{\beta' (\frac{N+p}{N})^{j}-1}\,dz\\
\geqslant\frac{(\mathcal{E}+1)^{-\gamma}}{\beta'}\Big(\frac{N}{N+p}\Big)^j\Big[(\mp u+(\mathcal{E}+1)\mathcal{I})^{\beta' (\frac{N+p}{N})^j}-(\mp\mu^\pm+(\mathcal{E}+1)\mathcal{I})^{\beta'(\frac{N+p}{N})^j}\Big].
\end{multline} Here we observe that as $\mp u+(\mathcal E+1)\mathcal I\geq \mp \mu^\pm+(\mathcal E+1)\mathcal I$, then
	by \eqref{eq5.8}, 
	\[
	(\mp\mu^\pm +(\mathcal E+1)\mathcal I)^\beta\leq 2((\mathcal E+1)\mathcal I)^\beta\quad
	\Rightarrow \quad \mp \mu^\pm \leq 2^{2d}(\mathcal E+2)\mathcal I\quad \Rightarrow\quad \mp\mu^\pm +(\mathcal E+1)\mathcal I \leq \gamma (\mathcal E+1)\mathcal I,
	\] from which the required \eqref{eq5.18} follows. If $q>1$, then
\begin{align*}
\int\limits^{\mp u}_{\mp \mu^{\pm}_o}\frac{|z|^{q-1}\,dz}{(z +(\mathcal{E}+1)\mathcal{I})^{q-\beta' (\frac{N+p}{N})^{j}}}
&\geqslant
\frac{1}{(\mp u+(\mathcal{E}+1)\mathcal{I})^{q-\beta' (\frac{N+p}{N})^{j}}} \int\limits^{\mp u}_{\min(\mp \mu^{\pm}_o, 0)}|z|^{q-1}\,dz\\
&=
\frac{\mp |u|^{q-1} u-|\min(\mp \mu^{\pm}_o,0)|^{q-1} \min(\mp \mu^{\pm}_o, 0)}{q\,(\mp u+(\mathcal{E}+1)\mathcal{I})^{q-\beta' (\frac{N+p}{N})^{j}}}.
\end{align*}
If $\pm \mu^{\pm}_o\geqslant 0$, using the algebraic Lemma \ref{lem2.1} and by the fact that $|\mu^{\pm}_o|=\pm \mu^{\pm}_o$
\begin{align*}
\mp |u|^{q-1} u-|\min(\mp \mu^{\pm}_o,0)|^{q-1} \min(\mp \mu^{\pm}_o, 0)&=\pm(|\mu^{\pm}_o|^{q-1}\mu^{\pm}_o-|u|^{q-1} u) \\
&\geqslant \pm \frac{1}{\gamma} (\mu^{\pm}_o-u) (\pm\mu^{\pm}_o+|u|)^{q-1}\geqslant\frac{1}{\gamma}(\pm(\mu^{\pm}_o-u))^q\\
&\geqslant \frac{1}{\gamma}(\mp u+(\mathcal{E}+1)\mathcal{I})^q-\frac{1}{\gamma}(\mathcal{E}+1)^{q}\mathcal{I}^q.
\end{align*}
And if $\pm \mu^{\pm}_o\leqslant 0$, then
$$\mp |u|^{q-1} u-|\min(\mp \mu^{\pm}_o,0)|^{q-1} \min(\mp \mu^{\pm}_o, 0)=(\mp u)^q\geqslant \frac{1}{\gamma}(\mp u+(\mathcal{E}+1)\mathcal{I})^q-\frac{1}{\gamma}(\mathcal{E}+1)^{q}\mathcal{I}^q.$$
 And hence
\begin{multline*}
\int\limits^{\mp u}_{\mp \mu^{\pm}_o}\frac{|z|^{q-1}\,dz}{(z+(\mathcal{E}+1)\mathcal{I})^{q-\beta' (\frac{N+p}{N})^{j}}}\geqslant
\gamma(\mp u+(\mathcal{E}+1)\mathcal{I})^{\beta' (\frac{N+p}{N})^{j}}- \frac{\gamma(\mathcal{E}+1)^q \mathcal{I}^q}{(\mp u+(\mathcal{E}+1)\mathcal{I})^{q-\beta' (\frac{N+p}{N})^{j}}}\geqslant \\\geqslant \gamma(\mp u+(\mathcal{E}+1)\mathcal{I})^{\beta' (\frac{N+p}{N})^{j}}-\gamma(\mathcal{E}+1)^\gamma \mathcal{I}^{\beta' (\frac{N+p}{N})^{j}},\,\,q>1,
\end{multline*}
from which the required \eqref{eq5.18} follows, this proves the claim.

Collecting \eqref{eq5.15}-\eqref{eq5.18}, using \eqref{eq5.6} and the inequality
$$\mathcal{I}^{\beta' (\frac{N+p}{N})^{j}}\leqslant \gamma \mathcal{I}^{q-p+1}\fint\limits_{I_{j-1}}\fint\limits_{B_{j-1}}(\mp u+(\mathcal{E}+1)\mathcal{I})^{\beta_{j-1}}\,dx dt,$$
we obtain
\begin{multline*}
\fint\limits_{I_j}\fint\limits_{B_j}(\mp u+(\mathcal{E}+1)\mathcal{I})^{\beta_j}\,dx dt\leqslant\\\leqslant  \gamma(j)(\mathcal{E}+1)^{\gamma(j)} \mathcal{I}^{(q+1-p)\frac{p}{N}}
\bigg(\fint\limits_{I_{j-1}}\fint\limits_{B_{j-1}}(\mp u+(\mathcal{E}+1)\mathcal{I})^{\beta_{j-1}}\,dx dt\bigg)^{\frac{N+p}{N}}.
\end{multline*}
Iterating this inequality, using the fact that $\beta'\leqslant \beta$, by Lemma \ref{lem5.1} we obtain
\begin{multline*}
\fint\limits_{I_n}\fint\limits_{B_n}(\mp u+(\mathcal{E}+1)\mathcal{I})^{\beta_n}\,dx dt\\
\leqslant  \gamma(n) (\mathcal{E}+1)^{\gamma(n)} \mathcal{I}^{(q+1-p)\frac{p}{N}\sum\limits_{j=0}^{n-1}(\frac{N+p}{N})^j}
\bigg(\fint\limits_{I_{0}}\fint\limits_{B_{0}}(\mp u +(\mathcal{E}+1)\mathcal{I})^{\beta_{0}}\,dx dt\bigg)^{(\frac{N+p}{N})^n}\\
=\gamma(\mathcal{E}+1)^\gamma \mathcal{I}^{(q+1-p) ((\frac{N+p}{N})^n-1)}\bigg(\fint\limits^{\tau+\mathcal{I}^{q-p+1} r^p}_{\tau}\fint\limits_{B_{3r}(y)}\big(\mp u +(\mathcal{E}+1)\mathcal{I}\big)^{p-1-q+\beta'\frac{N+p}{N}}\,dx dt\bigg)^{(\frac{N+p}{N})^n}\\
\leqslant \gamma(\mathcal{E}+1)^\gamma \mathcal{I}^{(q+1-p) ((\frac{N+p}{N})^n-1)}\Big(\mathcal{I}^{p-1-q+\beta'\frac{N+p}{N}}\Big)^{(\frac{N+p}{N})^n}
=\gamma(\mathcal{E}+1)^\gamma \mathcal{I}^{\beta_n}.
\end{multline*}
Taking into account that $\beta_n=s$ we arrive at the required \eqref{eq5.14}, this completes the proof of the lemma.
\end{proof}

\subsubsection{An Integral Bound Below}

\begin{lemma}\label{lem5.3}
For any $\delta \in (0, \big(\frac{1}{2}\big)^p)$ and some $\kappa>0$ depending only on the data,
there holds
\begin{equation}\label{eq5.19}
\frac{1}{r}\int\limits_\tau^{\tau+\delta \mathcal{I}^{q-p+1} r^p}\fint\limits_{B_{2r}(y)}| D u|^{p-1} dx dt\leqslant \gamma\,(\mathcal{E}+1)^\gamma\,\delta^{\kappa}\,\mathcal{I}^q.
\end{equation}
\end{lemma}
\begin{proof}
Use the H\"{o}lder inequality with $\bar{\beta}\in \big(0, \min (q, q\frac{p}{N(p-1)})\big)$, we obtain
\begin{multline}\label{eq5.20}
\int\limits_\tau^{\tau+\delta \mathcal{I}^{q-p+1} r^p}\fint\limits_{B_{2 r}(y)}| D u|^{p-1} dx dt\leqslant\\\leqslant 
\bigg(\int\limits_\tau^{\tau+(\frac{1}{2})^p \mathcal{I}^{q-p+1} r^p}\fint\limits_{B_{2 r}(y)}(\mp u+(\mathcal{E}+1)\mathcal{I})^{-1-\bar{\beta}}| D u|^{p} dx dt\bigg)^{\frac{p-1}{p}}\times\\
\times\bigg(\int\limits_\tau^{\tau+\delta \mathcal{I}^{q-p+1} r^p}\fint\limits_{B_{2r}(y)}(\mp u +(\mathcal{E}+1)\mathcal{I})^{(p-1)(1+\bar{\beta})}dx dt\bigg)^{\frac{1}{p}}.
\end{multline}
In the following we use the notation $s_1:=(p-1)(1+\overline\beta)$ and choose $s_2\in (s_1,p-1+q\frac{p}{N})$.
Then, by applying the Jensen inequality, H\"older inequality and Lemma \ref{lem5.2}, we get
\begin{align*}
\int\limits_\tau^{\tau+\delta \mathcal{I}^{q-p+1} r^p}\fint\limits_{B_{2 r}(y)}(\mp u &+(\mathcal{E}+1)\mathcal{I})^{s_1}dx dt\\
&\leq (\delta \mathcal I^{q-p+1}r^p)^{1-\frac {s_1}{s_2}}\left(\int_\tau^{\tau+(\frac34)^p\mathcal I^{q-p+1}r^p}\fint\limits_{B_{2 r}(y)}
(\mp u +(\mathcal{E}+1)\mathcal{I})^{s_2}\, dxdt\right)^{\frac{s_1}{s_2}}\\
&\leq \gamma(\mathcal E + 1)^\gamma \delta^{1-\frac{s_1}{s_2}}\, r^p \mathcal I^{q+\bar \beta (p-1)}.
\end{align*}
%\begin{equation*}
%\int\limits_\tau^{\tau+\delta \mathcal{I}^{q-p+1} r^p}\fint\limits_{B_{\frac{7}{4} r}(y)}(\mp u +(\mathcal{E}+1)\mathcal{I})^{(p-1)(1+\bar{\beta})}dx dt
%\leqslant \gamma (\mathcal{E}+1)^\gamma\, \delta\,r^p\mathcal{I}^{q+\bar{\beta}(p-1)}.
%\end{equation*}
We set $\kappa:=\frac1p(1-\frac{s_1}{s_2})$.

Consider the cylinders 
\[
Q:=B_{2 r}(y)\times (\tau, \tau+(\frac{1}{2})^p \mathcal{I}^{q-p+1} r^p)\quad \text{and}\quad
Q':=B_{\frac94r}(y)\times \left(\tau, \tau+(\frac{3}{4})^p\mathcal{I}^{q-p+1} r^p\right)
\]
and let $\zeta$ be a piecewise smooth cutoff function such that 
\[
\zeta=1\text{ on }Q,\quad \zeta=0\text{ on }\partial Q' \backslash (B_{3r}(y)\times\{\tau\}),\quad 0\leqslant \zeta \leqslant 1,\quad |D \zeta|\leqslant \frac{\gamma}{r},
\quad |\zeta_t|\leqslant \frac{\gamma}{r^p}\mathcal{I}^{p-1-q}.
\]
Use Lemma \ref{lem2.3} for the pair of cylinders $Q$ and $Q'$, we obtain
\begin{multline*}
\iint\limits_{Q}(\mp u +(\mathcal{E}+1)\mathcal{I})^{-1-\bar{\beta}} |D u|^p\,dx dt \leqslant \gamma \iint\limits_{Q'}\int\limits^{\mp u}_{\mp \mu^{\pm}_o}\frac{|z|^{q-1} dz}{(z +(\mathcal{E}+1)\mathcal{I})^{\bar{\beta}}}|\zeta_t|\,dx dt+\\+\gamma \iint\limits_{Q'}(\mp u +(\mathcal{E}+1)\mathcal{I})^{p-1-\bar{\beta}}|D \zeta|^p dx dt.
\end{multline*}
Estimating the first term of this inequality similarly to \eqref{eq5.12}, by Lemma \ref{lem5.2} we obtain
\begin{equation*}
\int\limits_{\tau}^{\tau+(\frac{1}{2})^p \mathcal{I}^{q-p+1} r^p}\fint\limits_{B_{2r}(y)}(\mp u +(\mathcal{E}+1)\mathcal{I})^{-1-\bar{\beta}} |D u|^p\,dx dt \leqslant \gamma (\mathcal{E}+1)^\gamma \mathcal{I}^{q-\bar{\beta}}.
\end{equation*}
Collecting the last three inequalities, from \eqref{eq5.20} we arrive at the required \eqref{eq5.19}, this completes the proof of the lemma.
\end{proof}

\begin{lemma}\label{lem5.4} There exists $\bar{\delta} \in (0, \big(\frac{1}{2}\big)^p(\mathcal{E}+1)^{-\gamma})$ such that
\begin{multline}\label{eq5.21}
\inf\limits_{\tau\leqslant t\leqslant \tau+\bar{\delta} \mathcal{I}^{q-p+1}r^p}\fint\limits_{B_{2r}(y)\times\{t\}}\pm \big(|\mu^{\pm}_o|^{q-1}\mu^{\pm}_o-
|u|^{q-1} u\big)\,dx\\
\geqslant 2^{-N-1}\mathcal{I}^q=2^{-N-1}\fint\limits_{B_r(y)\times\{\tau\}} \pm \big(|\mu^{\pm}_o|^{q-1}\mu^{\pm}_o -|u|^{q-1}u \big)\,dx.
\end{multline}
\end{lemma}
\begin{proof}
Let $\zeta(x)$ be a piecewise smooth cutoff function such that 
\[
\zeta(x)=1\text{ on }B_r(y),\quad \zeta(x)= 0\text{ on }\partial B_{2r}(y),\quad 0\leqslant \zeta(x)\leqslant 1,\quad |D\zeta(x)|\leqslant \frac{\gamma}{r}.
\]
Testing  \eqref{eq2.1} by $\zeta^p(x)$, we obtain for 
all $t\in (\tau, \tau+\delta \mathcal{I}^{q-p+1} r^p)$
$$2^{-N} \,\mathcal{I}^q
\leqslant  \fint\limits_{B_{2r}(y)\times\{t\}}\pm \big(|\mu^{\pm}_o|^{q-1}\mu^{\pm}_o-
|u|^{q-1} u\big)\,dx +\frac{\gamma}{r} \int\limits_\tau^{\tau+\delta \mathcal{I}^{q-p+1} r^p}\fint\limits_{B_{2r}(y)}| D u|^{p-1} dx dt,$$
and use Lemma \ref{lem5.3} with $\delta$ small enough, this proves the lemma.
\end{proof}

\subsubsection{Proof of Proposition \ref{pr5.1} Concluded}
Inequalities \eqref{eq5.14} and \eqref{eq5.21} ensure the existence of  $t' \in (\tau, \tau+\bar{\delta} \mathcal{I}^{q-p+1}r^p)$
such that
\begin{equation}\label{eq5.22}
\begin{aligned}
\fint\limits_{B_{2r}(y)\times\{t'\}} (\pm(\mu^{\pm}_o-u)+\mathcal{I})^{q s}\,dx
&\leqslant  \fint\limits_{B_{2r}(y)\times\{t'\}} (\mp u +(\mathcal{E}+1)\mathcal{I})^{q s}\,dx\\
&\leqslant\gamma (\mathcal{E}+1)^\gamma\mathcal{I}^{q s},\qquad  \qquad \text{for }1<s <\frac{p-1}{q} +\frac{p}{N},\\
%\text{and}\\
\fint\limits_{B_{2r}(y)\times\{t'\}} \pm(|\mu^{\pm}_o|^{q-1}\mu^{\pm}_o-|u|^{q-1} u)\,dx 
&\geqslant 2^{-N-1}\mathcal{I}^q.
\end{aligned}
\end{equation}

\begin{lemma}\label{lem5.5}
There exists $0<\epsilon\leqslant \frac{1}{\gamma (\mathcal{E}+1)^\gamma}$ such that
\begin{equation}\label{eq5.23}
|B_{2 r}(y)\cap\big\{ \pm(\mu^{\pm}_o-u(\cdot, t'))\geqslant \epsilon\,\mathcal{I}\big\}|\geqslant \frac{1}{\gamma(\mathcal{E}+1)^\gamma} |B_{2 r}(y)|.
\end{equation}
\end{lemma}
\begin{proof}
We will use the following inequality
$$\pm( \mu^{\pm}_o-u)\leqslant |\mu^{\pm}_o|+|u|,$$
which by  the algebraic lemma, Lemma \ref{lem2.1}  yields
\begin{equation*}
\pm (|\mu^{\pm}_o|^{q-1}\mu^{\pm}_o-|u|^{q-1}u)\leqslant \gamma (|\mu^{\pm}_o|+|u|)^{q-1} \pm(\mu^{\pm}_o-u)\leqslant \gamma \big[\pm(\mu^{\pm}_o-u)\big]^q,\quad q\leqslant 1,
\end{equation*}
and hence inequalities \eqref{eq5.22} yield
\begin{equation}\label{eq5.24}
	\begin{split}
2^{-N-1}\mathcal{I}^q
&\leqslant \gamma \fint\limits_{B_{2 r}(y)\times\{t'\}}[\pm(\mu^{\pm}_o-u)]^q\,dx\\
&\leqslant\epsilon^q\,\mathcal{I}^q+\gamma \fint\limits_{B_{2r}(y)\cap\{\pm(\mu^{\pm}_o- u(\cdot, t'))\geqslant \epsilon\mathcal{I}\}}[\pm(\mu^{\pm}_o-u)]^q\,dx\\
&\leqslant \gamma  \epsilon^q \mathcal{I}^q+
\gamma \mathcal{I}^q\bigg(\frac{\big|B_{2r}(y)\cap\{\pm(\mu^\pm-u(\cdot,t'))\geqslant \epsilon\mathcal I\}\big|}{|B_{2r}(y)|}\bigg)^{1-\frac{1}{s}},
\end{split}
\end{equation}
for $0<q\leq 1$.
We also need the inequality
$$|\mu^{\pm}_o|+|u|\leqslant 
\begin{cases}
\pm(\mu^{\pm}_o-u)\pm 2\mu^{\pm}_o\leqslant \pm(\mu^{\pm}_o-u)+2\mathcal{E} \mathcal{I},\quad \text{if}\quad \pm\mu^{\pm}_o\geqslant 0,\\
\mp 2u,\quad \pm\mu^{\pm}_o\leqslant 0,
\end{cases}$$
which by  the algebraic lemma, Lemma \ref{lem2.1} yields
\begin{align*}
\pm (|\mu^{\pm}_o|^{q-1}\mu^{\pm}_o-|u|^{q-1}u)&\leqslant \gamma (|\mu^{\pm}_o|+|u|)^{q-1} \pm(\mu^{\pm}_o-u)\\
&\leqslant \gamma [\pm(\mu^{\pm}_o-	u)]^q
\pm(2\mathcal{E})^{q-1}(\mu^{\pm}_o-u)\mathcal{I}^{q-1}\\
&\qquad \qquad \pm 2^{q-1} (\mu^{\pm}_o-u)( \mp u+ (\mathcal{E}+1)\mathcal{I})^{q-1},\quad q>1.
\end{align*}
And hence, by \eqref{eq5.22}, using the fact that $sq >1$ if $q>1$ we obtain
\begin{equation}\label{eq5.25}
	\begin{aligned}
2^{-N-1}\mathcal{I}^q
&\leqslant \gamma \fint\limits_{B_{2r}(y)\times\{t'\}}[\pm(\mu^{\pm}_o-u)]^q\,dx
+\gamma \mathcal{E}^\gamma \mathcal{I}^{q-1} \fint\limits_{B_{2r}(y)\times\{t'\}} \pm(\mu^{\pm}_o-u)\,dx\\
&\qquad \qquad +\gamma \fint\limits_{B_{2r}(y)\times\{t'\}} \pm(\mu^{\pm}_o-u)( \mp u+ (\mathcal{E}+1)\mathcal{I})^{q-1}\,dx\\
&\leqslant \gamma (\mathcal{E}+1)^\gamma (\epsilon^q+\epsilon) \mathcal{I}^q 
+\gamma \epsilon\mathcal I
\fint\limits_{B_{2r}(y)\times\{t'\}}( \mp u+ (\mathcal{E}+1)\mathcal{I})^{q-1}\,dx\\
&\qquad \qquad +\gamma \fint\limits_{B_{2r}(y)\cap\{\pm(\mu^{\pm}_o- u(\cdot, t'))\geqslant \epsilon\mathcal{I}\}}[\pm(\mu^{\pm}_o-u)]^q\,dx\\
&\qquad \qquad +\gamma (\mathcal{E}+1)^\gamma \mathcal{I}^{q-1} \fint\limits_{B_{2r}(y)\cap\{\pm(\mu^{\pm}_o- u(\cdot, t'))\geqslant \epsilon\mathcal{I}\}}\pm(\mu^{\pm}_o-u)\,dx\\
&\qquad \qquad +\gamma \left(\fint\limits_{B_{2r}(y)\cap\{\pm(\mu^{\pm}_o- u(\cdot, t'))\geqslant \epsilon\mathcal{I}\}}[\pm(\mu^{\pm}_o-u)]^q dx\right)^{\frac{1}{q}}\left(\fint\limits_{B_{2r}(y)\times\{t'\}}( \mp u+ (\mathcal{E}+1)\mathcal{I})^{q}\,dx\right)^{1-\frac{1}{q}}\\
&\leqslant \gamma (\mathcal{E}+1)^\gamma(\epsilon^q+ \epsilon) \mathcal{I}^q+
\gamma(\mathcal{E}+1)^\gamma \mathcal{I}^q\bigg(\frac{\big|B_{2r}(y)\cap\{\pm(\mu^{\pm}_o- u(\cdot, t'))\geqslant \frac{1}{2}\epsilon \mathcal{I}\}\big|}{|B_{2r}(y)|}\bigg)^{1-\frac{1}{s}}\\
&\qquad \qquad +\gamma(\mathcal{E}+1)^\gamma \mathcal{I}^q\bigg(\frac{\big|B_{2r}(y)\cap\{\pm(\mu^{\pm}_o- u(\cdot, t'))\geqslant \frac{1}{2}\epsilon \mathcal{I}\}\big|}{|B_{2r}(y)|}\bigg)^{1-\frac{1}{s q}}\\
&\qquad \qquad +\gamma(\mathcal{E}+1)^\gamma \mathcal{I}^q\bigg(\frac{\big|B_{2r}(y)\cap\{\pm(\mu^{\pm}_o- u(\cdot, t'))\geqslant \frac{1}{2}\epsilon \mathcal{I}\}\big|}{|B_{2r}(y)|}\bigg)^{\frac{1}{q}(1-\frac{1}{s})}.
\end{aligned}
\end{equation}
From \eqref{eq5.24}, \eqref{eq5.25}, choosing $\epsilon$ small enough we arrive at the required \eqref{eq5.23}, which completes the proof of the lemma.
\end{proof}
From Lemma \ref{lem5.5}, \eqref{eq5.9} follows, this proves Proposition \ref{pr5.1}.

\subsection{Proof of \eqref{eq1.9} Concluded}
Now, using Theorem \ref{th1.1}, from Proposition \ref{pr5.1} with $\mathcal{E}=\epsilon_*$ we arrive at 
\begin{equation}\label{eq5.26}
\mp u(x, t)\geqslant \sigma'_1\,\mathcal{I},\quad x\in  B_{4r}(y),
\end{equation}
for all
\begin{equation}\label{eq5.27}
t\in \left(t' +\frac{1}{2} B'_1 \mathcal{I}^{q-p+1} r^p, t'+B'_1 \mathcal{I}^{q-p+1} r^p\right).
\end{equation}
with some $\sigma'_1\in (0, 1)$, $B'_1 >1$ depending only on the data, provided that \eqref{eq5.1} holds with $\epsilon_*$ small enough.
To complete the proof of \eqref{eq1.9} we combine \eqref{eq5.4}, \eqref{eq5.5} and \eqref{eq5.26}, \eqref{eq5.27} and use a De Giorgi type lemma involving the initial data, Lemma \ref{lem2.9}, from which the required \eqref{eq1.9} follows.

\subsection{Proof of Corollary \ref{cor: wh}}
Now we prove \eqref{eq1.12}. We assume that $p >2$ and $0<q<p-1$, and
\begin{equation}\label{eq5.28}
\epsilon_*\,\mathcal{I}\leqslant \pm \mu^{\pm}_o \leqslant \Lambda\, \mathcal{I}.
\end{equation}

%\subsection{Proof of \eqref{eq1.12} Under Alternatives}

As in the proof of \eqref{eq1.9}
we assume that one of the following alternative cases are possible:
\begin{itemize}
	\item  either there exist a time level $\bar{t}\in (\tau, \tau + \mathcal{I}^{q-p+1}\,r^p)$ and a number $n_0\geq1$ such that%$n_0\geqslant n_*:=\dfrac{2 \Lambda}{\epsilon^2_*}$ such that
\begin{equation}\label{eq5.29}
|B_{4r}(y)\cap\big\{\mp u(\cdot, \bar{t}) \geqslant\frac{2^dn_0\Lambda}{\epsilon_*}\,\mathcal{I}\big\}|\geqslant \frac{1}{2 n^{\frac{1}{d}}_0}\,|B_{4r}(y)|,
\end{equation}
\item or for all $t\in (\tau, \tau +\mathcal{I}^{q-p+1}\,r^p)$ and all $n$, \eqref{eq5.29} is violated, i.e.
\begin{equation}\label{eq5.30}
|B_{4r}(y)\cap\big\{\mp u(\cdot, t) \geqslant\frac{2^dn\Lambda}{\epsilon_*}\,\mathcal{I}\big\}|< \frac{1}{2 n^{\frac{1}{d}}}\,|B_{4r}(y)|.
\end{equation}
Here $d>1$ is the number defined in Theorem \ref{th4.1}. 
\end{itemize}

\subsubsection{First Alternative}

First, we assume that \eqref{eq5.29} holds. Note that conditions \eqref{eq5.28} and our choices yield
\[
\mathcal{K}:= \frac{2^dn_0\Lambda}{\epsilon_*}\,\mathcal{I},\quad \alpha:=\frac{1}{2n_0^{\frac1d}}, \quad 0<\pm \mu^\pm\leqslant \Lambda \mathcal{I}
=\epsilon_*\alpha^d\mathcal{K}.
\]
%$$0 < \pm \mu^{\pm}_o\leqslant \epsilon_* \alpha^d\mathcal{K}\leqslant \epsilon_*\,\mathcal{K},\quad \mathcal{K}:=\frac{1}{2}\epsilon_*\,n_0\,\mathcal{I},\quad \alpha:=\frac{1}{2 n_0}.$$
Choosing $\epsilon_*$ smaller if needed, by Theorem \ref{th4.1}  we obtain
\begin{equation*}
\mp u(x, t)\geqslant \tilde{\sigma}_1\,\mathcal{I},\quad x\in  B_{4r}(y),
\end{equation*}
and hence
\begin{equation}\label{eq5.31}
\pm(\mu^{\pm}_o- u(x, t))\geqslant \tilde{\sigma}_1\,\mathcal{I},\quad x\in  B_{4r}(y),
\end{equation}
for all
\begin{equation}\label{eq5.32}
t\in\left (\bar t +\frac{1}{2} \tilde{B}_1 \mathcal{I}^{q-p+1} r^p, \bar t+\tilde{B}_1 \mathcal{I}^{q-p+1} r^p\right),
\end{equation}
with some $\tilde{\sigma}_1\in (0, 1)$, $\tilde{B}_1 >1$ depending only on the data and $\epsilon_*$, $\Lambda$.

\subsubsection{Second Alternative}
Set $\beta=\frac{1}{2 d}$ and $n_*:=\frac{2^d\Lambda}{\epsilon_*}+\Lambda+1$, under condition \eqref{eq5.30}, similarly to \eqref{eq5.8} we obtain for all $t\in (\tau, \tau+\mathcal{I}^{q-p+1} r^p)$
\begin{equation}\label{eq5.33}
	\begin{split}
\int\limits_{B_{4r}(y)}\big(\mp u(x, t)
&+(\mathcal{E}+1)\mathcal{I}\big)^\beta\,dx=\beta\int\limits^\infty_0 s^{\beta-1}|B_{4r}(y)\cap\big\{\mp u(\cdot, t)+(\mathcal{E}+1)\mathcal{I}\geqslant s\big\}|\,ds\\
&\leqslant (n_*\mathcal{I})^\beta |B_{4r}(y)|+\beta\,\int\limits^\infty_{n_*\mathcal{I}} s^{\beta-1}|B_{4r}(y)\cap\big\{\mp u(\cdot, t)+(\mathcal{E}+1)\mathcal{I}\geqslant s\big\}|\,ds \\
&\leqslant \gamma(\epsilon_*, \Lambda)\,\mathcal{I}^\beta\,|B_{4r}(y)|.
\end{split}
\end{equation}
Proposition \ref{pr5.1} with $\mathcal{E}=\Lambda$ ensures the existence of $\delta'$, $\epsilon' \in (0, \frac{1}{\gamma (\Lambda+1)^\gamma})$ depending only on the data and $\epsilon_*$, $\Lambda$ such that
$$|B_{2r}(y)\cap\{\pm(\mu^{\pm}_o-u(\cdot, t'))\geqslant \epsilon'\mathcal{I}\}|\geqslant \frac{1}{\gamma (\Lambda+1)^\gamma}|B_{2 r}(y)|,$$
for some time level $t'\in (\tau, \tau+\delta' \mathcal{I}^{q-p+1} r^p)$. By expansion of positivity, Lemma \ref{lem2.11}  we obtain
\begin{equation}\label{eq5.34}
\pm(\mu^{\pm}_o- u(x, t))\geqslant \tilde{\sigma}'_1\,\mathcal{I},\quad x\in  B_{4r}(y),
\end{equation}
for all
\begin{equation}\label{eq5.35}
t\in \left(t' +\frac{1}{2} \tilde{B}'_1 \mathcal{I}^{q-p+1} r^p, t'+\tilde{B}'_1 \mathcal{I}^{q-p+1} r^p\right),
\end{equation}
with some $\tilde{\sigma}'_1\in (0, 1)$, $\tilde{B}'_1 >1$ depending only on the data and $\epsilon_*$, $\Lambda$.
The number $\epsilon_*$ was defined depending only on the data, so \eqref{eq5.31}, \eqref{eq5.32} and \eqref{eq5.34}, \eqref{eq5.35}
together with a De Giorgi type lemma involving the initial data, Lemma \ref{lem2.10} yield the required \eqref{eq1.12}, \eqref{eq1.13} with the corresponding constants depending only on the data and $\Lambda$, this completes the proof of Corollary \ref{cor: wh}.

\section{Appendix A - The Doubly Degenerate Case} \label{sec:app}

\noindent In this section we prove the H\"{o}lder continuity of locally bounded solutions to \eqref{eq1.1}, \eqref{eq1.2}. This result is already known, see for instance \cite{Gia}, \cite{Hen1, Hen2}, \cite{Iva1}-\cite{Iva4}, \cite{Kuu1, Kuu2}, \cite{Lia}, \cite{Por}, \cite{Urb}, \cite{Vaz}, \cite{Ves}, \cite{Wu}. We show here a different proof, based on the new form of the expansion of positivity. The main step in the proof of this result is the following proposition.

\subsection{Main Proposition} Let us fix $(x_0, t_0)\in \Omega_T$, construct the cylinder
$$\mathcal{Q}_{r, b\, \omega^{q-p+1} r^p}:=B_{8r}(x_0)\times (t_0- b\,\omega^{q-p+1} r^p, \, t_0)\subset \Omega_T$$ 
and let $\mu^+$, $\mu^-$ and $\omega$ be the numbers such that
\begin{equation}\label{eq6.1}
\mu^+\geqslant \sup\limits_{\mathcal{Q}_{r, b\,\omega^{q-p+1} r^p}} u,\qquad \mu^-\leqslant \inf\limits_{\mathcal{Q}_{r, b\, \omega^{q-p+1} r^p}} u,\qquad \omega  = \mu^+ -\mu^-,
\end{equation}
where $b>1$ will be fixed depending only on the data.

\begin{propo}\label{pr6.1}
Let $q<p-1$ and $p>2$,
let u be a locally bounded, local, weak solution to \eqref{eq1.1}, \eqref{eq1.2} in $\Omega_T$.
There exist numbers $b >1$, $\sigma_0$, $\eta_0$, $\epsilon_0\in (0, 1)$  depending only on the data such that if
\begin{equation}\label{eq6.2}
\max\big(\mu^+, -\mu^-\big)\leqslant (1+\eta_0)\, \omega,
\end{equation}
then
\begin{equation}\label{eq6.3}
\osc\limits_{\mathcal{Q}_{\epsilon_0 r, b(\sigma_0 \omega)^{q-p+1} (\epsilon_0 r)^p}} u \leqslant \sigma_0\,\omega.
\end{equation}
\end{propo}

\begin{proof}
Fix $\epsilon_*\in (0, 1/4)$ to be defined depending only on the data, the following two cases are possible
\begin{equation}\label{eq6.4}
\min (\mu^+, -\mu^-)\leqslant \epsilon_*\,\omega,
\end{equation}
or
\begin{equation}\label{eq6.5}
\min (\mu^+, -\mu^-) \geqslant \epsilon_*\,\omega.
\end{equation}
In what follows, without loss, we will assume that 
\begin{equation}\label{eq6.6}
\begin{cases}
\min (\mu^+, -\mu^-)=-\mu^-\\
\text{and}\\
\max (\mu^+, -\mu^-)=\mu^+.
\end{cases}
\end{equation}
 The case
 \begin{equation}\label{eq6.7}
 \begin{cases}
\min (\mu^+, -\mu^-)=\mu^+,\\
\text{and}\\
\max (\mu^+, -\mu^-)=-\mu^-
\end{cases}
\end{equation}
can be considered completely similarly, we will make the necessary comments during the proof.

\subsection{Proof of Proposition \ref{pr6.1} Under Condition \eqref{eq6.4}}

\subsubsection{Two Alternatives }

In the cylinder $\mathcal{Q}_{6r, b \omega^{q-p+1} r^p}$ consider the cylinder 
$$Q':=B_{\frac{3}{4} r}(y)\times (t_0-b\,\omega^{q-p+1} r^p, t_0-(b-1)\,\omega^{q-p+1} r^p).$$
The following two alternative cases are possible, either
\begin{equation}\label{eq6.8}
|Q'\cap\{u\geqslant \mu^+-\frac{1}{4} \omega\}|\leqslant \nu |Q'|,
\end{equation}
or
\begin{equation}\label{eq6.9}
|Q'\cap\{u\geqslant \mu^+-\frac{1}{4} \omega\}|\geqslant \nu |Q'|,
\end{equation}
with a constant $\nu\in (0, 1)$ to be defined depending only on the data.
\begin{remark}
In the case \eqref{eq6.7} holds, we change the alternatives, i.e. either
\begin{equation*}
|Q'\cap\{u\leqslant \mu^-+\frac{1}{4} \omega\}|\leqslant \nu |Q'|,
\end{equation*}
or
\begin{equation*}
|Q'\cap\{u\geqslant \mu^-+\frac{1}{4} \omega\}|\geqslant \nu |Q'|\,.
\end{equation*}
\end{remark}

\subsubsection{Proof of Proposition \ref{pr6.1} Under Alternative \eqref{eq6.8}}
Choose $\nu=\frac{1}{\gamma}\in (0, 1)$, a De Giorgi type lemma, Lemma \ref{lem2.7}, which is applicable by \eqref{eq6.2}, yields
$$\mu^+-u(x, \bar{t})\geqslant \frac{1}{8}\,\omega,\quad x\in B_{\frac{3}{8} r}(y),\quad \bar{t}:=t_0-(b-1)\omega^{q-p+1} r^p.$$
Note that we can assume that $\mu^+=\max (\mu^+, -\mu^-)\geqslant \frac{1}{4}\omega$, since, otherwise, by \eqref{eq6.4} we obtain
\begin{equation}\label{eq6.10}
\osc\limits_{\mathcal{Q}_{r, b\omega^{q-p+1} r^p}} u\leqslant \bigg( \frac{1}{4}-\epsilon_* \bigg)\,\omega \leqslant \frac{1}{2}\omega\,.
\end{equation}
So, we can use a De Giorgi type lemma involving the initial data, Lemma \ref{lem2.10}, which ensures the existence of $\sigma_1=\sigma_1(b)\in (0, 1)$ such that
$$\mu^+-u(x, t)\geqslant \sigma_1\,\omega,\quad (x, t)\in \mathcal{Q}_{\frac{3}{16} r, \frac{1}{2}b \omega^{q-p+1} r^p},$$
by choosing $b>2$ (so that $(b-1) \ge b/2$, and the diffusion starts from a previous time), yielding
\begin{equation}\label{eq6.11}
\osc\limits_{\mathcal{Q}_{\frac{3}{16} r, \frac{1}{2} b\omega^{q-p+1} r^p}} u\leqslant (1-\sigma_1)\,\omega.
\end{equation}

\subsubsection{Proof of Proposition \ref{pr6.1} Under Alternative \eqref{eq6.9}}
We will use Theorem \ref{th1.1}\footnote{Similarly, it is possible to use Theorem \ref{th1.2}.}. Measure-theoretic information \eqref{eq6.9} implies (by definition of $\omega$)
\[ |B_{\frac{3}{4}r}(y)\cap \{(u(x,t^*)-\mu^{-}) \ge \frac{1}{C} \omega\}| \ge |B_{\frac{3}{4}r}(y)\cap \{u(x,t^*) \ge \mu^{-}+ \frac{3}{4} \omega\}| \ge \nu |B_{\frac{3}{4}r}|,\]
for any $C\geq\frac 34$ and for some $t^*$ in the interval 
\[(t_0-b\,\omega^{q-p+1} r^p,\,\, t_0-(b-1)\,\omega^{q-p+1} r^p)\,.\]
Applying Theorem \ref{th1.1} (repeatedly, if needed) we have that there exist $B>1$, $\sigma_2$, $\epsilon_*\in (0, 1)$ depending only on the data, such that
\[u(x, t)\geqslant \sigma_2\,\omega, \quad  \text{for a.e.} \quad x \in B_{\frac{3}{8}r}(y),\]
and times 
\[t \in \{t_0+(- (b-1) \omega^{q-p+1}r^p,\, 0)\} \subset \{t^*+\bigg(\frac{B}{2} (\omega/C)^{q-p+1} r^p,\,  B (\omega/C)^{q-p+1} r^p\bigg) \} \,,\]
for $b-1>B/2$ and for $C$ big enough. This estimate yields (by condition \eqref{eq6.2}) eventually
\begin{equation}\label{eq6.12}
\osc\limits_{\mathcal{Q}_{\frac{1}{8} r, \frac{1}{2} b\omega^{q-p+1} r^p}} u\leqslant \mu^+-\sigma_2 \omega\leqslant (1+\eta_0-\sigma_2)\omega\leqslant (1-\frac{1}{2}\sigma_2)\,\omega,
\end{equation}
provided that $\eta_0=\sigma_2/2$.

\subsubsection{Proof of Proposition \ref{pr6.1} Under Condition \eqref{eq6.5}}

Condition \eqref{eq6.5} together with condition \eqref{eq6.2} imply that
\begin{equation}\label{eq6.13}
\epsilon_*\,\omega \leqslant \min(\mu^+, -\mu^-)\leqslant \max(\mu^+, -\mu^-)\leqslant (1+\eta_0)\,\omega\leqslant 2\omega,
\end{equation}
which means that both $\mu^+$ and $-\mu^-$ satisfy \eqref{eq6.13}. In this case we can use the expansion of positivity, Lemma \ref{lem2.11}. More precisely, we can choose in Lemma \ref{lem2.11} a number $B>b$ depending only on the data, and  define $$\bar{r}:=\Big(\frac{b}{B}\Big)^{\frac{1}{p}}r,\quad\text{and}\quad Q'':=B_{\bar{r}}(y)\times (t_0-B\omega^{q-p+1}\bar{r}^p, t_0)\subset \mathcal{Q}_{r, b \omega^{q-p+1}r^p}.$$ 
The following two alternative cases are possible: either
\begin{equation}\label{eq6.14}
|B_{\bar{r}}(y)\cap\{u(\cdot, t_0-B\omega^{q-p+1}\bar{r}^p)\leqslant \mu^-+\frac{1}{4}\omega\}|\leqslant \frac{1}{2}|B_{\bar{r}}(y)|,
\end{equation}
or
\begin{multline}\label{eq6.15}
|B_{\bar{r}}(y)\cap\{u(\cdot, t_0-B\omega^{q-p+1}\bar{r}^p)\leqslant \mu^+-\frac{3}{4}\omega\}|\geqslant \\\geqslant
|B_{\bar{r}}(y)\cap\{u(\cdot, t_0-B\omega^{q-p+1}\bar{r}^p)\leqslant \mu^-+\frac{1}{4}\omega\}|\geqslant \frac{1}{2}|B_{\bar{r}}(y)|\,.
\end{multline}
Estimate \eqref{eq6.14} can be refined by 
\[|B_{\bar{r}}(y)\cap\{u(\cdot, t_0-B\omega^{q-p+1}\bar{r}^p)\leqslant \mu^-+\frac{\epsilon_*}{4}\omega\}|\leqslant \frac{1}{2}|B_{\bar{r}}(y)|,\]
and estimate \eqref{eq6.15} can be refined by 
\[|B_{\bar{r}}(y)\cap\{u(\cdot, t_0-B\omega^{q-p+1}\bar{r}^p)\leqslant \mu^+-\frac{\epsilon_*}{4}\omega\}|\geqslant  \frac{1}{2}|B_{\bar{r}}(y)|\,,\]
in order to meet the assumptions of Lemma \ref{lem2.11}, that  implies
$$\pm(\mu^{\pm}-u(x, t))\geqslant \sigma_3 \omega,\quad (x, t)\in Q^-_{\frac{1}{2}\bar{r}, \frac{1}{2}B \omega^{q-p+1}\bar{r}^p}(x_0, t_0),$$
with some $\sigma_3\in (0, 1)$ depending only on the data. And hence
\begin{equation}\label{eq6.16}
\osc\limits_{\mathcal{Q}_{\frac{1}{2}\bar{r}, \frac{1}{2} b\omega^{q-p+1}\bar{r}^p}}u\leqslant (1-\sigma_3)\,\omega.
\end{equation}

\subsubsection{Proof of Proposition \ref{pr6.1} Concluded}
Collect estimates \eqref{eq6.10}-\eqref{eq6.12} and \eqref{eq6.16} and choose 
\[\sigma_0:=\max(1/2,\,1-\sigma_1,\, 1-\sigma_2/2,\, 1-\sigma_3), \quad \text{and} \quad \epsilon_0:=\frac{1}{8} \sigma^{p-1-q}_0\,\big(\frac{b}{B}\big)^{\frac{1}{p}}\,, \quad \text{and} \quad \eta_0:=\frac{1}{2}\,\sigma_2\,\] we arrive at the required 
\eqref{eq6.3}, which completes the proof of Proposition \ref{pr6.1}.
\end{proof}

\subsection{H\"{o}lder Continuity}
Fix $(x_0, t_0)\in \Omega_T$  and construct a cylinder $\mathcal{Q}_{2R}\subset \Omega_T$
$$
Q_R:=
B_R(x_0)\times (t_0-R^{q+1}, t_0).
$$
If for all radii $\rho \in (0, R]$ 
$$\osc\limits_{Q_\rho} u\leqslant \,C_*\,\rho,$$
with some $C_*>1$ to be defined depending only on the data, then there is nothing to prove. Assume that there exists $\rho_0\in (0, R]$ such that
\begin{equation}\label{eq6.17}
\osc\limits_{Q_{\rho_0}} u\geqslant \,C_*\,\rho_0.
\end{equation}
In this case set $\mu^+_0:=\sup\limits_{Q_{\rho_0}} u$, $\mu^-_0:=\inf\limits_{Q_{\rho_0}} u$ and $\omega_0:=2\max(\mu^+_0, -\mu^-_0)$,
by \eqref{eq6.17} 
$$\omega_0\geqslant \osc\limits_{Q_{\rho_0}} u\geqslant C_* \rho_0,$$
and hence
$$Q_{\rho_0, b\,\omega^{q-p+1}_0\rho^p_0}=B_{\rho_0}(x_0)\times (t_0-b\,\omega^{q-p+1}_0 \rho^p_0, t_0)\subset Q_{\rho_0},$$
 provided that $C^{p-1-q}_*\geqslant b$. The number $b>1$ will be fixed depending only on the data.
By our choices
\begin{equation}\label{eq6.18}
\max(\mu^+_0, -\mu^-_0)=\frac{1}{2}\,\omega_0\,< (1+\eta_0)\,\omega_0,
\end{equation}
where $\eta_0\in (0, 1]$ to be defined.

\subsubsection{Reduction to Oscillation Near Zero}

Proposition \ref{pr6.1} ensures the existence of $b$, $\epsilon_0$, $\eta_0$, $\sigma_0 \in (0, 1)$ such that
\begin{equation}\label{eq6.19}
\osc\limits_{Q_{r_1, b\,\omega^{q-p+1}_1 r^p_1}} u\leqslant \omega_1,\quad r_1=\epsilon_0\,\rho_0,\quad \omega_1=\sigma_0\,\omega_0.
\end{equation}
We can repeat the previous arguments assuming
on each step that 
\begin{equation}\label{eq6.20}
\max\big(\mu^+_{j-1}, -\mu^-_{j-1}\big)\leqslant (1+\eta_0)\,\omega_{j-1}
\end{equation}
and obtain
\begin{equation}\label{eq6.21}
\osc\limits_{Q_{r_j, b\,\omega^{q-p+1}_j r^p_j}} u\leqslant \omega_j,\quad r_j=\epsilon^j_0\,\rho_0,\quad \omega_j=\sigma^j_0\,\omega_0.
\end{equation}

\subsubsection{Reduction to Oscillation Away From Zero}

Assume now that $j_0\geqslant 1$ is the first number such that 
\begin{equation}\label{eq6.22}
\begin{cases}
\osc\limits_{Q_{r_{j_0}, b\,\omega^{q-p+1}_{j_0} r^p_{j_0}}} u\leqslant \omega_{j_0},\\
\text{and}\\
\max\big(\mu^+_{j_0}, -\mu^-_{j_0}\big)\geqslant (1+\eta_0)\,\omega_{j_0}.
\end{cases}
\end{equation}
Inequalities \eqref{eq6.22} yield
$$
\begin{cases}
\mu^-_{j_0}\geqslant \frac{\eta_0}{1+\eta_0}\mu^+_{j_0}\geqslant \eta_0\,\omega_{j_0},& \text{if}\quad \mu^+_{j_0}=\max(\mu^+_{j_0}, -\mu^-_{j_0}),\\
-\mu^+_{j_0}\geqslant -\frac{\eta_0}{1+\eta_0} \mu^-_{j_0}\geqslant \eta_0\,\omega_{j_0},& \text{if}\quad -\mu^-_{j_0}=\max(\mu^+_{j_0}, -\mu^-_{j_0}).
\end{cases}
$$
By the fact that the second inequality in \eqref{eq6.22} is violated for $j=j_0-1$ (for $j=0$ this inequality is violated by \eqref{eq6.18}), we have
\begin{multline}\label{eq6.23}
\eta_0\,\omega_{j_0}\leqslant \frac{\eta_0}{1+\eta_0}\,\mu^+_{j_0}\leqslant \mu^-_{j_0}\leqslant \mu^+_{j_0-1}\leqslant 
\max(\mu^+_{j_0-1}, -\mu^-_{j_0-1})\leqslant\\\leqslant (1+\eta_0) \omega_{j_0-1}=\frac{1+\eta_0}{\sigma_0}\omega_{j_0},\qquad \text{if}\quad
\mu^+_{j_0}=\max(\mu^+_{j_0}, -\mu^-_{j_0}).
\end{multline}
Similarly,
\begin{multline}\label{eq6.24}
\eta_0\,\omega_{j_0}\leqslant -\frac{\eta_0}{1+\eta_0}\mu^-_{j_0}\leqslant -\mu^+_{j_0}\leqslant -\mu^-_{j_0}\leqslant -\mu^-_{j_0-1}\leqslant \max(\mu^+_{j_0-1}, -\mu^-_{j_0-1})\leqslant\\\leqslant (1+\eta_0)\, \omega_{j_0-1}=\frac{1+\eta_0}{\sigma_0}\omega_{j_0},\qquad \text{if}\quad
-\mu^-_{j_0}=\max(\mu^+_{j_0}, -\mu^-_{j_0}).
\end{multline}
Let us consider the case $\mu^+_{j_0}=\max(\mu^+_{j_0}, -\mu^-_{j_0})$, the  case $-\mu^-_{j_0}=\max(\mu^+_{j_0}, -\mu^-_{j_0})$ is analogous. By \eqref{eq6.23}  $u$ is a non-negative 
solution to \eqref{eq1.1}, \eqref{eq1.2} in the cylinder $Q_{r_{j_0}, b\omega^{q-p+1}_{j_0} r^p_{j_0}}$ such that
\begin{equation}\label{eq6.25}
\eta_0\,\omega_{j_0}\leqslant \mu^-_{j_0}\leqslant u\leqslant\mu^+_{j_0}\leqslant \frac{(1+\eta_0)^2}{\eta_0 \sigma_0}\,\omega_{j_0} \quad \text{in}\quad Q_{r_{j_0}, b\omega^{q-p+1}_{j_0} r^p_{j_0}}.
\end{equation}
Introduce the change of variables and new unknown function (for the details we refer the reader, for example to \cite[Section 4.5]{Bog2})
$$\tau=\frac{t}{\omega^{q-p+1}_{j_0}},\qquad v=\Big(\frac{u}{\omega_{j_0}}\Big)^q,$$
then $v$ is a non-negative solution to the  parabolic $p$-Laplacian ($p>2$)
\begin{equation}\label{eq6.26}
\begin{cases}
v_\tau-div\tilde{\mathbf{A}}(x, \tau, v, D v)=0,\quad (x, \tau)\in Q_{r_{j_0}, b\, r^p_{j_0}},\\
\tilde{\mathbf{A}}(x, \tau, v, D v)\,D v\geqslant \tilde{K}_1\,|D v|^p,\,\,\,\tilde{K}_1=\tilde{K}_1(K_1, \sigma_0, \eta_0)>0,\\
|\tilde{\mathbf{A}}(x, \tau, v, D v)|\leqslant \tilde{K}_2\,|D v|^{p-1},\,\,\,\tilde{K}_2=\tilde{K}_2(K_2, \sigma_0, \eta_0)>0,\\
\eta_0^q\leqslant v\leqslant \frac{(1+\eta_0)^{2q}}{(\eta_0 \sigma_0)^q}.
\end{cases}
\end{equation}
Moreover, using the first inequality in \eqref{eq6.22}, by the last inequality in \eqref{eq6.26} and by the evident fact that 
\begin{equation*}
a^q-b^q\leqslant
\begin{cases}
(a-b)^q,\quad a\geqslant b\geqslant 0,\quad 0<q\leqslant1,\\
q(a-b)(a^{q-1}+b^{q-1}),\quad a\geqslant b\geqslant 0,\quad q>1,
\end{cases}
\end{equation*}
we obtain
\begin{equation*}
\osc\limits_{Q_{r_{j_0}, r^p_{j_0}}} v\leqslant \frac{q+1}{\omega^q_{j_0}}\max\Big[\omega^q_{j_0}, \omega_{j_0}\,\Big([\mu^-_{j_0}]^{q-1}+[\mu^+_{j_0}]^{q-1}\Big) \Big]\leqslant \gamma_0(\sigma_0, \eta_0):=\tilde{\omega}_{j_0}.
\end{equation*}
which yields
\begin{equation}\label{eq6.27}
\osc\limits_{Q_{r_{j_0}, b\,\tilde{\omega}^{2-p}_{j_0} r^p_{j_0}}} v\leqslant \osc\limits_{Q_{r_{j_0}, r^p_{j_0}}} v\leqslant \tilde{\omega}_{j_0}.
\end{equation}
By \cite[Chapter 3]{DiB1} inequality \eqref{eq6.27} ensures the existence of $\tilde{\epsilon}$, $\tilde{\sigma}\in (0, 1)$
such that 
\begin{equation}\label{eq6.28}
\begin{cases}
\tilde{r}_{j_0+j}:=\tilde{\epsilon}^j r_{j_0},\quad \tilde{\omega}_{j_0+j}:=\tilde{\sigma}^j\,\tilde{\omega}_{j_0},\\
\osc\limits_{Q_{\tilde{r}_{j_0+j}, b\,\tilde{\omega}^{2-p}_{j_0+j} \tilde{r}^p_{j_0+j}}} v\leqslant \tilde{\omega}_{j_0+j},& j\geqslant 0.
\end{cases}
\end{equation}
Returning to the original variables, redefining $r_{j_0+j}=\tilde{\epsilon}^j_0 r_{j_0}$ with $\tilde{\epsilon}_0:=\tilde{\epsilon}_0(\sigma_0, \eta_0, \tilde{\epsilon})\in (0, 1)$ and choosing $\omega_{j_0+j}:=\gamma_0(\sigma_0, \eta_0)\,\tilde{\sigma}^j\,\omega_{j_0+j}$, from \eqref{eq6.28} we get
\begin{equation}\label{eq6.29}
\osc\limits_{Q_{r_{j_0+j}, b\omega^{q-p+1}_{j_0+j} r^p_{j_0+j}}} u\leqslant \omega_{j_0+j},\qquad j\geqslant 0.
\end{equation}

\subsubsection{The Final Argument}
To complete the proof of the H\"{o}lder continuity we collect estimates \eqref{eq6.21}, \eqref{eq6.29}. Redefining $r_j$, $\omega_j$
we arrive at 
\begin{equation}\label{eq6.30}
\begin{cases}
\epsilon:=\epsilon_0 \tilde{\epsilon}_0,\quad \sigma:=\max(\sigma_0, \tilde{\sigma})\in (0, 1),\quad \omega'_0:=\gamma_0(\sigma_0, \eta_0)\omega_0,\\
r_j:=\epsilon^j\,\rho_0,\quad\omega_j:=\sigma^j\,\omega'_0,\qquad
\osc\limits_{Q_{r_j, b \,\omega_j^{q-p+1} r^p_j}} u\leqslant \omega_j,\quad j\geqslant 0.
\end{cases}
\end{equation}
The H\"{o}lder continuity of $u$ follows from \eqref{eq6.30}
by standard iterative arguments, see, for example \cite[Chapter 3]{DiB1}, this completes the proof of
the H\"{o}lder continuity.

\section*{Appendix B - Tools of the Trade}
In this Appendix we collect all the tools that are instrumental for the arguments above, and that can be found in literature as classical results and known facts.

\subsection{Mollification in Time}
The discontinuity of the field into the divergence term of \eqref{eq1.1} results in a lack of regularity of the time derivative $u_t$, that exists in the sense of distribution only, 
see \cite{Lad} Sec. 13 of Ch. III (pages 224-233).  In order to overcome the lack of regularity in the time variable, we define the following 
mollification in time:
$$\llbracket v \rrbracket_h(x, t):=\frac{1}{h}\int\limits_0^t e^{\frac{s-t}{h}}\,v(x, s)\,ds,\quad v\in L^1(\Omega_T).$$
We refer the reader to \cite{Kin} for various properties of this mollification.

\subsection{Algebraic Lemma}
The following lemma can be extracted from \cite[Lemma 2.1]{Bog1}

\begin{lemma}\label{lem2.1}
Let $q>0$. There exists a constant $c = c(q)>0$ such that, for all $a, b\in \mathbb{R}$, the following inequality holds true:
 \begin{equation*}
 \frac{1}{c}\,\big(|a|+|b|\big)^{q-1}|a-b|\leqslant ||a|^{q-1}a -|b|^{q-1} b|\leqslant c\,\big(|a|+|b|\big)^{q-1}|a-b|.
 \end{equation*}
\end{lemma}

% \subsection{Notion of Parabolicity}
% The following lemma will be used in the sequel, it can be extracted, for example from \cite{Bog2}.
% \begin{lemma}\label{lem2.12}
% Let $u$ be a local weak sub(super)-solution to \eqref{eq1.1}, \eqref{eq1.2}. Then, for any
% $k\in \mathbb{R}$, the truncation $k\pm (u-k)_{\pm}$ is a local weak sub(super)-solution to \eqref{eq1.1}, \eqref{eq1.2}.
%  \end{lemma}

\subsection{Local energy estimates}
The following lemma can be found, for example  in \cite[Proposition 2.1]{Bog2}

\begin{lemma}\label{lem2.2}
Let $u$ be a local weak sub (super)-solution to \eqref{eq1.1}, \eqref{eq1.2} in $\Omega_T$. Then there exists $\gamma>0$ depending only on the data such that for every cylinder $Q^-_{r, \theta}(y, s) \subset\Omega_T$,
%$Q^-_{r, \theta}(y, s) \subset Q^-_{8r, 8\theta}(y, s)\subset \Omega_T$, 
every
$k\in \mathbb{R}$ and any smooth $\zeta(x, t)$ which is zero for $(x, t) \in \partial B_r(y)\times (s-\theta, s)$ one has
\begin{multline}\label{eq2.2}
\max\left\{\sup\limits_{s-\theta\leqslant t\leqslant s}\int\limits_{B_r(y)\times\{t\}}g_{\pm}(u, k)\,\zeta^p\,dx,\ 
\frac1\gamma\iint\limits_{Q^-_{r,\theta}(y, s)}|D(u-k)_{\pm}|^p\,\zeta^p\,dx dt\right\}\\ \quad \\
\leqslant \int\limits_{B_r(y)\times\{s-\theta\}}g_{\pm}(u, k)\,\zeta^p\,dx+\gamma\iint\limits_{Q^-_{r, \theta}(y, s)}\Big[g_{\pm}(u, k)\zeta^{p-1}\,|\zeta_t|+(u-k)_{\pm}^p\,|D \zeta|^p\Big]\,dx\,dt.
\end{multline}
Here
$$g_{\pm}(u, k):=q\,\int\limits_0^{(u-k)_{\pm}}|z \pm k|^{q-1}\,z\,dz.$$
\end{lemma}

\noindent Let us construct a cylinder $Q^-_{r, \theta}(y, s) \subset\Omega_T$,
%Q^-_{r, \theta}(y, s) \subset Q^-_{8r, 8\theta}(y, s)\subset \Omega_T$.
For a function $u: \Omega_T \rightarrow \mathbb{R}$, locally bounded from above (below), let $\mu^+$ ( $\mu^-$) a number such that
\[\mu^+\geqslant \bigg(\sup\limits_{Q^-_{r, \theta}(y, s)} u\, \bigg) \quad \text{or, respectively}\quad \Big(\mu^-\leqslant \inf\limits_{Q^-_{r, \theta}(y, s)} u\Big).\]
\begin{lemma}\label{lem2.3}
Let $u$ be a locally bounded from above (below), local weak sub (super)-solution to \eqref{eq1.1}, \eqref{eq1.2} in $\Omega_T$. Then  for every cylinder 
$Q^-_{r, \theta}(y, s) \subset\Omega_T$,
%$Q^-_{r, \theta}(y, s) \subset Q^-_{8r, 8\theta}(y, s)\subset \Omega_T$, 
every
$\epsilon \in (0, q)$, every $\delta >0$ such that $\pm \mu^{\pm}< \delta$  and any piecewise smooth function $\zeta(x, t)$ which is zero at $\partial B_r(y)\times (s-\theta, s)$ one has
\begin{equation}\label{eq2.3}
	\begin{split}
\sup\limits_{s-\theta\leqslant t \leqslant s}\int\limits_{B_r(y)\times\{t\}}\int\limits^{\mp u}_{\mp \mu^{\pm}}
&\frac{|z|^{q-1}\,dz}{(z +\delta)^\epsilon}\,\zeta^p\,dx
+\epsilon\,\iint\limits_{Q^-_{r,\theta}(y, s)}\frac{|D u|^p}{(\mp u+\delta)^{\epsilon+1}}\,\zeta^p\,dx dt\\
&\leqslant \int\limits_{B_r(y)\times\{s\}}\int\limits^{\mp u}_{\mp \mu^{\pm}}\frac{|z|^{q-1}\,dz}{(z +\delta)^\epsilon}\,\zeta^p\,dx
+\gamma \iint\limits_{Q^-_{r,\theta}(y, s)}\int\limits^{\mp u}_{\mp \mu^{\pm}}\frac{|z|^{q-1}\,dz}{(z +\delta)^\epsilon}\,|\zeta_t|\,\zeta^{p-1}\,dxdt\\
&\qquad +\frac{\gamma}{\epsilon^{p-1}}\iint\limits_{Q^-_{r,\theta}(y, s)}
(\mp u+\delta)^{p-1-\epsilon}|D \zeta|^p dx dt,
\end{split}
\end{equation}
with a constant $\gamma > 0$ depending only on the data.
\end{lemma}

\begin{proof}
Test \eqref{eq2.1} by $(\mp u +\delta)^{-\epsilon}\,\zeta^p$,
the use of such a test function is justified in a standard way, by making use of the 
exponential time mollification  $\llbracket u \rrbracket_h$. Using \eqref{eq1.2} and the Young inequality, we arrive at \eqref{eq2.3}.
\end{proof}

\subsection{Expansion of Positivity as for Parabolic $p$-Laplacian}
The following  lemma can be found, for example in  \cite[Lemma 3.3]{Bog2}

\begin{lemma}\label{lem2.11}
 Let $u$ be a locally bounded, local, weak sub(super)-solution to \eqref{eq1.1}, \eqref{eq1.2} in $\Omega_T$, $q>0$, $p>2$ and suppose also 
that
\begin{equation}\label{eq2.27}
\lambda\,\omega \leqslant \pm \mu^{\pm}\leqslant \Lambda\,\omega,
\end{equation}
with some $0<\lambda <\Lambda$ and
\begin{equation}\label{eq2.28}
\big|B_r(y)\cap\big\{\pm(\mu^{\pm}-u(\cdot, s))\geqslant a\,\omega\big\}\big|\geqslant \alpha |B_r(y)|,
\end{equation}
with some $a<\frac{1}{2}\,\lambda$ and some $\alpha \in (0, 1)$. Then there exist constants $B>1$, $\eta \in (0, 1)$ depending
only on the data,  $a$, $\alpha$, $\lambda$, $\Lambda$ such that
\begin{equation}\label{eq2.29}
\pm(\mu^{\pm}-u)\geqslant \eta\,a\,\omega \quad \text{in}\quad  B_{2r}(y)\times \left(s+\frac{1}{2} B\,\omega^{q-p+1}\,r^p, s+\,B\,\omega^{q-p+1}\,r^p\right),
\end{equation}
provided that $B_{2r}(y)\times (s, s+ B\,\omega^{q-p+1}\,r^p)\subset \Omega_T$.
 \end{lemma}

\subsection{A De Giorgi Type Lemma}

 The proof of the following lemma is almost standard and uses Lemma \ref{lem2.2} and Sobolev embedding theorem (see, e. g. \cite[Lemma 2.2]{Lia1}).
 
\begin{lemma}\label{lem2.7}
Let $u$ be a locally bounded from above (below), local, weak sub (super)-solution to \eqref{eq1.1}, \eqref{eq1.2} in $\Omega_T$ and let $q>0$, $p>1$. Fix $\mathcal{K} >0$, there exists $\nu\in (0, 1)$ depending only on the data and $\mathcal{K}$, $r$, $\theta$ such that if
\begin{equation}\label{eq2.15}
\big|Q^-_{r, \theta}(y, s)\cap \big\{\pm(\mu^{\pm}-u)\leqslant \mathcal{K} \big\}\big|\leqslant \nu |Q^-_{r, \theta}(y, s)|,
\end{equation}
then either
\begin{equation}\label{eq2.16}
|\mu^{\pm}| >8\,\mathcal{K}
\end{equation}
or
\begin{equation}\label{eq2.17}
\pm(\mu^{\pm}-u)\geqslant \frac{1}{2}\,\mathcal{K},\quad (x, t)\in Q^-_{\frac{1}{2}r, \frac{1}{2}\theta}(y, s).
\end{equation}
\end{lemma}

The proof of the next lemma is completely similar to that of Lemma \ref{lem2.7} and  can be found, for example in \cite[Lemma 2.5]{Skr}.

\begin{lemma}\label{lem2.8}
Let $u$ be a locally bounded from above (below), local, weak sub (super)-solution to \eqref{eq1.1}, \eqref{eq1.2} in $\Omega_T$ and let $q>0$, $p>1$.
Fix $\mathcal{K}>0$, there exists $\nu\in (0, 1)$ depending only on the data and $\mathcal{K}$  $r$, $\theta$ such that if
\begin{equation}\label{eq2.18}
\big|Q^-_{r, \theta}(y, s)\cap \big\{\mp u\leqslant \mathcal{K}\big\}\big|\leqslant \nu |Q^-_{r, \theta}(y, s)|,
\end{equation}
then either
\begin{equation}\label{eq2.19}
\pm \mu^{\pm} >8\,\mathcal{K}
\end{equation}
or
\begin{equation}\label{eq2.20}
\mp u\geqslant \frac{1}{2}\,\mathcal{K},\quad (x, t)\in Q^-_{\frac{1}{2}r, \frac{1}{2}\theta}(y, s)\,.
\end{equation}
\end{lemma}

\begin{remark}
The number $\nu \in (0, 1)$ in \eqref{eq2.15}, \eqref{eq2.18}  can be chosen such that
\begin{equation*}
\nu\leqslant \frac{1}{\gamma}\,\frac{\mathcal{K}^{q-p+1} r^p}{\theta}\Big[1+\frac{\mathcal{K}^{q-p+1} r^p}{\theta}\Big]^{-\frac{N+p}{p}}\,.
\end{equation*}
\end{remark}
%
%\section*{Data availability statement}
%This is a purely theoretical/mathematical study; no experimental or new datasets were generated. All derivations and analytical results are included in the manuscript.

\section*{Acknowledgements and A.I. disclosure}
I.I.~Skrypnik is partially supported  by a grant
from the Simons Foundation (SFI-PD-Ukraine-00017674, I. Skrypnik). 
S.~Ciani and M.~Galeotti acknowledge the funding of the Department
of Mathematics of the University of Bologna and, partially, GNAMPA (INdAM) funding.
\vskip0.1cm \noindent We used Artificial Intelligence tools
only for drawing the figures at pages 3, 4,
and double-checking the computations of our last version. All the ideas, technical computations,
statements and even the possible errors or inaccuracies belong to the authors,
who take full responsibility of the content of the present work.

\small 
\medskip

CONTACT INFORMATION

\medskip

\noindent Igor I.~Skrypnik\\Institute of Applied Mathematics and Mechanics,
National Academy of Sciences of Ukraine, Gen. Batiouk Str. 19, 84116 Sloviansk, Ukraine\\
ihor.skrypnik@gmail.com

\vskip0.2cm \noindent 
S. Ciani \& M. Galeotti\\
Università di Bologna Alma Mater Studiorum,\\ Piazza Porta San Donato 5, 40127, Bologna, Italy\\
mattia.galeotti4@unibo.it $\&$ simone.ciani3@unibo.it

\end{document}